\documentclass[11pt,a4paper]{article}

\usepackage[margin=1in]{geometry}
\usepackage{iftex}
\ifPDFTeX
  \usepackage[T1]{fontenc}
\fi
\usepackage{lmodern}
\usepackage{amsmath,amssymb,amsthm}
\usepackage{microtype}
\allowdisplaybreaks[1]
\usepackage[unicode,hidelinks,bookmarksnumbered,hypertexnames=false]{hyperref}
\hypersetup{
  pdftitle={Scaling relations for the three-dimensional Ising model},
  pdfauthor={Xinyi Li, Wenjiu Mei and Aoteng Xia}
}

\theoremstyle{plain}
\newtheorem{theorem}{Theorem}[section]
\newtheorem{proposition}[theorem]{Proposition}
\newtheorem{lemma}[theorem]{Lemma}
\newtheorem{corollary}[theorem]{Corollary}

\numberwithin{equation}{section}

\title{Scaling relations for the
three-dimensional Ising model}

\author{%
  Xinyi Li\thanks{Beijing International Center for Mathematical Research,
    Peking University. \href{mailto:xinyili@bicmr.pku.edu.cn}{\texttt{xinyili@bicmr.pku.edu.cn}}}
  \and
  Wenjiu Mei\thanks{School of Mathematical Sciences,
    Peking University. \href{mailto:meiwen9@outlook.com}{\texttt{meiwen9@outlook.com}}}
  \and
  Aoteng Xia\thanks{School of Mathematics and Statistics,
    Central South University. \href{mailto:xiaaoteng@csu.edu.cn}{\texttt{xiaaoteng@csu.edu.cn}}}
}

\date{22 December 2026}

\newcommand{\Z}{\mathbb Z}
\newcommand{\E}{\mathbb E}
\newcommand{\PP}{\mathbb P}
\newcommand{\bc}{\beta_{\mathrm c}}
\newcommand{\eps}{\varepsilon}
\newcommand{\av}[1]{\langle #1\rangle}
\newcommand{\ff}{\mathrm f}
\newcommand{\ww}{\mathrm w}
\newcommand{\pif}{\pi_{\ff}}
\newcommand{\piw}{\pi_{\ww}}
\newcommand{\rf}{\rho_{\ff}}
\newcommand{\rw}{\rho_{\ww}}
\newcommand{\1}{\mathbf 1}
\newcommand{\uu}{\mathbf u}
\newcommand{\go}{\leftrightarrow}
\newcommand{\Cov}{\operatorname{Cov}}
\newcommand{\Var}{\operatorname{Var}}
\newcommand{\arx}[1]{\mbox{\href{https://arxiv.org/abs/#1}{arXiv:#1}}}

\newcommand{\cC}{\mathcal C}

\newcommand{\lowf}{\underline{\rho}_{\ff}}
\newcommand{\loww}{\underline{\rho}_{\ww}}
\newcommand{\highf}{\overline{\rho}_{\ff}}
\newcommand{\highw}{\overline{\rho}_{\ww}}
\newcommand{\cB}{\mathcal B}
\newcommand{\etal}{\underline{\eta}}
\newcommand{\etau}{\overline{\eta}}
\newcommand{\zeroav}[1]{\av{#1}_{\Z^3,0}^{\ff}}
\newcommand{\dd}{\mathrm d}
\newcommand{\piz}{\phi_{\Z^3}^{\ff}}
\newcommand{\joint}{\mathcal J}
\newcommand{\diam}{\operatorname{diam}}

\newcommand{\block}[1]{\overline{\sigma}_{#1}}
\newcommand{\muplus}{\mu_{\Lambda_{4L}}^+}
\newcommand{\ent}[2]{D\bigl(#1\,\Vert\,#2\bigr)}
\newcommand{\sgn}{\operatorname{sgn}}

\newcommand{\cI}{\mathcal{I}}
\newcommand{\journalref}[5]{%
  \href{https://doi.org/#1}{\emph{#2} \textbf{#3} (#4), #5}}
\newcommand{\hexagonref}[1]{%
  \mbox{\href{https://hexagonmath.org/pdf/#1}{Hexagon:#1}}}

\begin{document}

\maketitle

\vspace{-1em}

\begin{abstract}
For the critical Ising model on $\mathbb{Z}^3$, we establish scaling
relations without assuming the existence of critical exponents.
In particular, if the two-point exponent $\eta$ exists, then the free
and wired FK one-arm exponents $\rho_{\mathrm{f}}, \rho_{\mathrm{w}}$
and the critical isotherm exponent $\delta$ exist and satisfy
$\rho_{\mathrm{f}} = \rho_{\mathrm{w}} = (1+\eta)/2 = 3/(\delta+1)$.
We also prove a Gladkov-type three-point inequality for FK-Ising
on locally finite graphs. Combining our results with recent estimates
of Huang~\cite{Hua,HuaCFT}, we determine, up to multiplicative constants, the probability
that a fixed number of prescribed points in $\mathbb{Z}^3$ belong to
the same critical FK cluster.
\end{abstract}

\section{Introduction}\label{s:intro}

Consider the nearest-neighbour Ising model on $\Z^3$ at the critical inverse temperature $\bc$.
At zero field, the Edwards--Sokal coupling \cite{ES} with $q=2$ and $p=1-e^{-2\bc}$ gives
\[
 G(x)=\zeroav{\sigma_0\sigma_x}=\phi_{\Z^3}^{\ff}(0\go x).
\]
For integers $R\ge0$ write $g(R)=G(R\uu_1)$, where $\uu_1$ is the first coordinate vector. Put
$|x|=\|x\|_\infty$, $\Lambda_R=\{x\in\Z^3:|x|\le R\}$ and
$\partial\Lambda_R=\Lambda_{R+1}\setminus\Lambda_R$. We keep all edges meeting $\Lambda_R$ and
impose boundary conditions on $\partial\Lambda_R$. The free and wired one-arm probabilities are
\[
 \pif(R)=\phi_{\Z^3}^{\ff}(0\go\partial\Lambda_R),\qquad
 \piw(R)=\phi_{\Lambda_R}^{\ww}(0\go\partial\Lambda_R)=\av{\sigma_0}_{\Lambda_R,0}^{+}.
\]
Following the convention that the two-point exponent in dimension $d$ is $d-2+\eta$, we put
\[
 \begin{aligned}
 1+\etal&=\liminf_{R\to\infty}\frac{-\log g(R)}{\log R},
 &\qquad 1+\etau&=\limsup_{R\to\infty}\frac{-\log g(R)}{\log R},\\[4pt]
 \lowf&=\liminf_{R\to\infty}\frac{-\log\pif(R)}{\log R},
 &\highf&=\limsup_{R\to\infty}\frac{-\log\pif(R)}{\log R},\\[4pt]
 \loww&=\liminf_{R\to\infty}\frac{-\log\piw(R)}{\log R},
 &\highw&=\limsup_{R\to\infty}\frac{-\log\piw(R)}{\log R}.
 \end{aligned}
\]
We write $\eta$, $\rf$ and $\rw$ when the corresponding limits exist.
\begin{theorem}\label{t:arms}
For critical FK-Ising on $\Z^3$,
\begin{equation}\label{arms}
 \loww\le\lowf\le \frac{1+\etal}{2}\le\highw\le\highf\le\frac{1+\etau}{2}.
\end{equation}
Moreover,
\begin{equation}\label{onesided}
 \frac{1+\etal}{2}-\loww
 \le\frac{\etal(\etau-\etal)}{1+\etau-2\etal},
 \qquad
 \loww\ge\frac{1}{2}+\frac{\etal}{2(3-4\etal)} .
\end{equation}
\end{theorem}

By \eqref{arms}, if either one-arm exponent exists, it equals $(1+\etal)/2$. When
$\etal=\etau$, the first inequality in \eqref{onesided} forces both exponents to exist, as recorded in the following corollary. Let us also  define the magnetization $m(h)$ in a uniform field $h>0$ and, when the second limit
exists, the critical isotherm exponent $\delta$ by
\[
 m(h)=\av{\sigma_0}_{\Z^3,h}^{\ff}
      =\lim_{R\to\infty}\av{\sigma_0}_{\Lambda_R,h}^{\ff},\qquad
 \frac{1}{\delta}=\lim_{h\downarrow0}\frac{\log m(h)}{\log h}.
\]

\begin{corollary}\label{cor:match}
Suppose that the two-point exponent $\eta$ exists, i.e.,
\begin{equation}\tag{PE}\label{power}
             G(x)=|x|^{-1-\eta+o(1)}\qquad (|x|\to\infty).
\end{equation}
Then the one-arm exponents $\rf,\rw$ and the critical isotherm exponent $\delta$ exist and satisfy
\[
 \rf=\rw=\frac{1+\eta}{2}=\frac{3}{\delta+1}.
\]
\end{corollary}

The proofs of Theorem~\ref{t:arms} and Corollary~\ref{cor:match}
do not use the recent three-dimensional two-point estimates of
\cite{HuaCFT,Shm,CLMX,Wan,Hub} or the polynomial upper bounds of
\cite{Pei}.

According to Corollary~\ref{cor:match}, when $\eta$ exists,
$\pif(R)$, $\piw(R)$, $\sqrt{g(R)}$ and $m(1/(R^3\sqrt{g(R)}))$ all decay as $R^{-(\eta+1)/2+o(1)}$.  Under a recently proved bubble bound (see \eqref{ub} below, \cite[Theorem~5.1, (5.1) and (3.9)]{HuaCFT}; see also \cite[Theorem~2.11]{CLMX}),  
we can compare all four quantities up to constants uniform in $R$,
even without assuming that $\eta$ exists.

\begin{proposition}\label{p:sharp}
Assume the bubble bound
\begin{equation}\tag{UB}\label{ub}
 \cB(R):=\sum_{x\in\Lambda_R}G(x)^2\lesssim R^3g(R)^2
 \qquad (R\ge1).
\end{equation}
Then, uniformly in $R\ge1$,
\[
 \pif(R)\asymp\piw(R)\asymp
 m\!\left(\frac{1}{R^3\sqrt{g(R)}}\right)\asymp\sqrt{g(R)} .
\]
\end{proposition}

The free one-arm lower bound relies on a three-point estimate.
For Bernoulli bond percolation, Gladkov \cite[Theorem~6.2, (13)]{Gla}
proved that the square of the three-point function is bounded by eight
times the product of the three two-point functions. Van Engelenburg,
Garban, Panis and Severo \cite[discussion following (4.79)]{EGPS}
suggested that a similar bound should hold for FK-Ising.
We now present the following Gladkov-type inequality we obtain.

\begin{theorem}\label{t:three}
Let $\phi$ be the free FK-Ising measure on a locally finite graph
$G=(V,E)$ with arbitrary edge parameters. For $x,y\in V$ and $A\subseteq V$,
\begin{equation}\label{three}
 \phi(x\go y,\,x\go A)
 \le 2\sqrt{\phi(x\go y)\,\phi(x\go A)\,\phi(y\go A)}.
\end{equation}
In particular, if every path from $x$ to $y$ meets $A$, then
\begin{equation}\label{separator}
 \phi(x\go y)\le 4\phi(x\go A)\,\phi(y\go A).
\end{equation}
\end{theorem}

For critical FK-Ising on $\Z^3$, \eqref{three} is sharp up to a
constant when $A$ is a singleton. For a finite set $K$, let $\joint(K)$
be the event that all points of $K$ lie in a single cluster.

\begin{theorem}\label{t:many}
Let $\phi=\piz$ and $K=\{x_1,\ldots,x_k\}\subset\Z^3$ with $k\ge2$ distinct
points. Write $D=\diam K$, let $L_1\le\cdots\le L_{k-1}$ be the edge lengths
of a minimum spanning tree of $K$ in the maximum norm, and put
$d_i=\min_{j<i}|x_i-x_j|$ for $2\le i\le k$. Then
\begin{equation}\label{many}
 \phi(\joint(K))\asymp_k \pif(D)\prod_{j=1}^{k-1}\pif(L_j)
         \asymp_k \pif(D)\prod_{i=2}^{k}\pif(d_i).
\end{equation}
The constants depend only on $k$, uniformly over all locations and orderings.
\end{theorem}

If the enumeration starts with a pair at distance $D$, the
conditional probability that $x_i$ joins the cluster of its predecessors,
given that they are connected, is comparable to $\pif(d_i)$ for $i\ge3$.
For three points, \eqref{many} gives
\[
 \piz(x\go y,\,x\go z)\asymp
 \sqrt{G(x-y)G(x-z)G(y-z)}.
\]

For the upper bound in Theorem~\ref{t:many} we combine the finite-graph
inequality of Proposition~\ref{p:graph-many} with Proposition~\ref{p:sharp}
and \eqref{powers}, both proved under \eqref{ub}. The lower bound for
general $k$ also uses the comparison of the free and plus spin laws
in Section~\ref{s:sharp} and two estimates of Huang,
the uniform factorization of a close pair \cite[Theorem~7.1]{HuaCFT}
and the effect of a distant pin \cite[Theorem~14.8, (14.19)]{HuaCFT}.
For $k=3$, the pointwise form of Huang's finite-graph inequality
replaces these two estimates (Appendix~\ref{s:three-lower}).

With the multipoint estimates of Theorem~\ref{t:many} in hand,
standard arguments yield two further results for the collection
of all FK clusters meeting $\Lambda_R$. The first establishes
tightness of the joint laws of their rescaled counting measures
as $R\to\infty$. The second gives sharp moment estimates for the
largest cluster volume in $\Lambda_R$ and uniform bounds on local
cluster volumes over all locations and scales.
We record both results without proof.

Put $v_R=R^3\sqrt{g(R)}$ and $Q=[-1,1]^3$.
Enumerate the clusters $\cC_1,\cC_2,\ldots$
meeting $\Lambda_R$ in decreasing order of their volume in $\Lambda_R$,
breaking ties deterministically. Associate with each cluster the
rescaled counting measure
\[
 \nu_{i,R}=\frac{1}{v_R}
 \sum_{x\in\cC_i\cap\Lambda_R}\delta_{x/R},
\]
and complete the sequence with zero measures.

\pagebreak[2]
On the space of sequences of finite positive measures on $Q$ with
square-summable masses we use the metric
\[
 d(\boldsymbol{\mu},\boldsymbol{\nu})
 =\left(\sum_{i\ge1}d_{\mathrm{BL}}(\mu_i,\nu_i)^2\right)^{1/2},
\]
where $d_{\mathrm{BL}}$ denotes the bounded Lipschitz distance.

\begin{proposition}\label{p:tightness}
The laws of $(\nu_{i,R})_{i\ge1}$ under $\phi$ are tight with respect
to $d$ as $R\to\infty$. Moreover,
\[
 \lim_{N\to\infty}\sup_{R\ge1}
 \E_\phi\left[\sum_{i>N}\nu_{i,R}(Q)^2\right]=0.
\]
\end{proposition}

The same estimates give control of cluster volumes simultaneously
over locations and scales. Write $\Lambda_r(x)=x+\Lambda_r$ and
\[
 L_r(x)=\max_{\cC}|\cC\cap\Lambda_r(x)|,
\]
where the maximum runs over all FK clusters.

\begin{proposition}\label{p:cluster-volumes}
For every integer $m\ge2$, uniformly in $R\ge1$,
\[
 \E_\phi[L_R(0)^m]
 \asymp_m
 \E_\phi\left[\sum_{\cC}|\cC\cap\Lambda_R|^m\right]
 \asymp_m v_R^m.
\]
Moreover, for every $\eps>0$ and every integer $m\ge1$,
uniformly in $R,\lambda\ge1$,
\[
 \phi\left(
 \max_{\substack{x\in\Lambda_R\\1\le r\le R}}
 \left(\frac rR\right)^\eps
 \frac{L_r(x)}{v_r}>\lambda
 \right)
 \lesssim_{\eps,m}\lambda^{-m}.
\]
\end{proposition}

\subsection{Related works}\label{s:related}

In dimension three, two of the relations in Corollary~\ref{cor:match} have
long been known in one direction. Assuming the relevant exponents exist,
\[
 \frac{3}{\delta+1}\le\frac{1+\eta}{2},
 \qquad
 \rw\le\frac{1+\eta}{2}.
\]
The first inequality goes back to Buckingham and Gunton \cite{BG} and was
proved rigorously by Fisher~\cite{Fis}. The second follows from an observation
of Tasaki \cite[Appendix, p.~63]{Tas}. Centre two boxes of radius $R$ at $0$ and
$(2R+2)\uu_1$. Pinning both boundaries to plus separates the interiors and,
by Griffiths' inequalities, can only increase the two-point function. Thus
\[
 g(2R+2)\le\piw(R)^2.
\]

In dimension two, Wu's asymptotics \cite{Wu} and the RSW estimates of
Duminil-Copin, Hongler and Nolin \cite{DHN} give
\[
 \pif(R)\asymp\piw(R)\asymp\sqrt{g(R)}\asymp R^{-1/8}.
\]
Camia, Garban and Newman \cite{CGN} proved that $m(h)\asymp h^{1/15}$.
Duminil-Copin and Manolescu \cite{DM} established scaling relations for the
planar random-cluster model with $1\le q\le4$. In higher dimensions the
one-arm exponent can depend on the boundary condition. Van Engelenburg,
Garban, Panis and Severo \cite{EGPS} proved that $\rw=1$ for $d\ge4$, while
$\rf=1$ for $d=4$ and $\rf=2$ for $d\ge6$.

In dimension three, Aizenman, Duminil-Copin and Sidoravicius \cite{ADS}
proved continuity of the spontaneous magnetization at criticality, so
$\piw(R)\to0$. Pei \cite{Pei} obtained polynomial upper
bounds on both one-arm probabilities and on $m(h)$.
Under \eqref{power},
Duminil-Copin and Panis \cite[\mbox{Theorem~1.5}]{DP} proved that $\eta\le1/2$.
Together with Tasaki's observation, this gives the first bound below.
Van Engelenburg, Garban, Panis and Severo
\cite[Theorem~1.12]{EGPS} proved the second under the same assumption.
\[
 \piw(R)\ge R^{-3/4+o(1)},\qquad \pif(R)\ge R^{-5/4+o(1)}.
\]
Proposition~\ref{p:free} extends Tasaki's bound to $\pif$ up to a
factor of two, improving the exponent in the second bound from
$5/4$ to $3/4$.

Our work with Ge on the semi-infinite Ising model \cite{GLMX} led us
to compare the one-arm probabilities with the square root of the two-point function.
Huang \cite[Theorems~1.1 and 14.8]{HuaCFT} uses multiscale capacity
estimates for random currents to study this comparison and the scaling
limit of the three-dimensional Ising spin field. Chang, Liu, Ma and
Xu \cite[Section~3.5, pp.~14--15]{CLMX} also use a compensating field
on a separator divided into patches. Our argument keeps the spin means
fixed while changing the couplings (Lemma~\ref{l:remove}) and compares
the volume and surface costs in a single cube.

For independent percolation on general graphs, Hutchcroft
\cite[Theorem~II.3.1]{Hut} proved a higher-order Gladkov inequality by
partitioning the marked points into three sets. We obtain a bound in terms
of pair probabilities for FK-Ising on finite graphs
(Proposition~\ref{p:graph-many}).

\subsection{Proof overview}\label{s:overview}

In Section~\ref{s:free} we prove Theorem~\ref{t:three} by exploring
one FK cluster. The GHS inequality bounds the conditional covariance of
two connection indicators throughout the exploration. This proof is
independent of Huang's one-bubble inequality and of all estimates
specific to $\Z^3$. Applying
\eqref{separator} to a plane gives the free one-arm lower bound
(Proposition~\ref{p:free}). The same exploration with a separate stopping
threshold for each target gives Proposition~\ref{p:graph-many}.

Section~\ref{s:proof} starts with two ways to select a positive block spin.
One can flip a free configuration according to the sign of its total spin,
or impose a distant plus boundary. We compare the two states on the event
that the average spin in a central cube reaches half the magnetization
guaranteed by the boundary. Proposition~\ref{p:surface} bounds how much
the boundary can increase its probability. Proposition~\ref{p:field}
bounds its probability in the free state. Comparing the two bounds in
Section~\ref{s:pe} gives the upper bound on the wired arm in
Theorem~\ref{t:arms}. The field estimate used to prove the second
bound also gives the critical isotherm in Corollary~\ref{cor:match}.
Under \eqref{ub} the same argument gives the wired one-arm bound
$\piw(R)\lesssim\sqrt{g(R)}$ in Proposition~\ref{p:sharp}.
We can then cover the separating layer with a bounded number of patches.
Taking $s=L=R$ in Proposition~\ref{p:surface} shows that a plus boundary
on $\partial\Lambda_{4R}$ can increase the probability of any spin
event in $\Lambda_R$ by at most a constant factor.

In Section~\ref{s:many} we apply Proposition~\ref{p:graph-many} to
obtain the upper bound in Theorem~\ref{t:many}. For the lower bound we
remove one point of a closest pair and ask it to connect to an auxiliary
site near the other point. If the two resulting clusters are distinct,
wiring a surrounding boundary joins them. We estimate the change in
the two-point function caused by this wiring. Averaging over the
auxiliary site then gives the cost of one arm.

Section~\ref{s:cut} proves the surface estimate. We separate two sets of
pinned spins by cancelling the positive bias on an intermediate layer.
The cost is at most one binary choice per patch of the layer.
Section~\ref{s:field} proves Proposition~\ref{p:field}. The field
conjugate to the total spin marks the vertices of a random current.
We count the marks that still contribute to the susceptibility and
use Huang's finite-graph inequality in \eqref{meeting} to estimate
how frequently two pairs of marks meet.

\medskip\noindent
We write $A\lesssim B$ if $A\le CB$ for a constant independent of the scales,
and $A\asymp B$ if both comparisons hold. A subscript indicates an allowed
dependence of the constants. We assume familiarity with the Ising and FK-Ising
models, including the FKG inequality and comparison between boundary
conditions (CBC).

\medskip\noindent
\emph{Acknowledgements.}
XL is supported by Beijing Natural Science Foundation (JQ26001), the
National Key R\&D Program of China (No.~\mbox{2021YFA1002700}) and National
Natural Science Foundation of China (No.~12631006). WM is supported by
National Natural Science Foundation of China (T2225001).

\medskip\noindent
\emph{AI statement.}
The results and proofs presented in this paper were
obtained through extensive discussions with AI. We worked with AI
to develop the main arguments, refine the technical details, simplify
the proofs and improve the exposition. We take full responsibility
for the correctness of the results and proofs.

\section{From a single cluster to the free one-arm bound}\label{s:free}

In the lattice model the spatial Markov property and comparison of
boundary conditions give $\pif(R)\le\piw(R)$. We also recall the
Messager--Miracle-Sol\'e inequalities \cite{MMS}. The function $g$ is
nonincreasing and
\begin{equation}\label{mms}
                   g(\|x\|_1)\le G(x)\le g(\|x\|_\infty).
\end{equation}
In particular the existence of the limit defining $\eta$ is equivalent
to \eqref{power}.

\subsection{One source and two targets}\label{s:one-source}

Paths from $z$ to $x$ and $y$ may have a long common initial segment.
The product of the two connection probabilities charges twice for this
segment. At the other extreme, the bound by $\phi(x\go y)$ ignores the cost
of reaching the two targets from $z$. We reveal just enough of the
cluster of $z$ to combine the two bounds. Once the conditional probability
of reaching $x$ is $\lambda$, the product term costs at most
$\lambda$ times the conditional probability of reaching $y$. A covariance
error of size $\phi(x\go y)$ is then incurred only on the fraction of
explorations which get this far. That fraction is at most
$\phi(x\go z)/\lambda$. We implement the stopping rule by varying the
parameter of a single edge, so there is no overshoot.

\begin{proof}[Proof of Theorem~\ref{t:three}]
It suffices to consider finite graphs. As finite sets $W$ increase to $V$,
the free measures on the induced subgraphs $G[W]$ increase to $\phi$.
Since each connection is witnessed by a finite path, \eqref{three} with
target $A\cap W$ passes to the limit.

\smallskip\noindent
\emph{A single source.}
Let $A=\{z\}$, put $U=\1_{\{x\go z\}}$, $V=\1_{\{y\go z\}}$ and write
$a=\phi[U]$, $b=\phi[V]$, $c=\phi(x\go y)$. We may suppose that $abc>0$
and that all edge parameters lie in $(0,1)$, by continuity.

Starting with $H=\{z\}$, test edges from the connected set $H$ already
reached from $z$ to its complement. Contract open edges into $H$ and
delete closed edges. By the spatial Markov property the untested edges
have the FK-Ising law with $H$ wired. Denote this law by $\nu$. We also
allow the parameter of one edge leaving $H$ to vary. In all these laws,
\begin{equation}\label{fk-cov}
 \Cov_\nu(U,V)\le \nu(x\go y)-\nu[U]\nu[V]\le c .
\end{equation}
The first inequality follows from $\{UV=1\}\subseteq\{x\go y\}$.
If either target lies in $H$, the middle expression is zero. Otherwise,
give the wired cluster spin plus in the Edwards--Sokal coupling. The
resulting spin law $\mu$ has means $\nu[U],\nu[V]$ at $x,y$ and
$\av{\sigma_x\sigma_y}_\mu=\nu(x\go y)$. Thus the middle expression is
$\Cov_\mu(\sigma_x,\sigma_y)$.
All tested edges have at least one endpoint in $H$. Thus the couplings
on the complement of $H$ are unchanged, and the edges to $H$ induce
nonnegative fields there. By the GHS inequality \cite{GHS} the spin
covariance can only increase when these fields are removed. Griffiths'
inequalities \cite{KS} then bound it by the zero-field correlation on the
original graph, which is $c$. The same pair bound holds if we wire a
deterministic set $H$ and leave the couplings off $H$ unchanged.

Fix $\lambda\in[a,1]$. We claim that at any stage of the exploration,
\begin{equation}\label{fk-stop}
 \nu[U]\le\lambda
 \quad\Longrightarrow\quad
 \nu[UV]\le\lambda\,\nu[V]+\frac{c}{\lambda}\,\nu[U].
\end{equation}

When $\nu[U]=\lambda$ this follows from \eqref{fk-cov}. When there are no
edges left to test, $U$ is constant and the assertion is immediate.

Suppose now that $\nu[U]<\lambda$ and choose an untested edge $e$
leaving $H$. Let $\nu_0,\nu_1$ be the laws conditional on $e$ being
closed and open, respectively. For $0\le t\le1$ put
$\nu_t=(1-t)\nu_0+t\nu_1$. Varying the FK parameter of $e$ leaves
both conditional laws fixed and varies its open probability continuously
from zero to one. Thus \eqref{fk-cov} applies to every $\nu_t$.
By FKG, $\nu_t[U]$ is nondecreasing in $t$. Let $t_*$ be the largest
$t$ for which $\nu_t[U]\le\lambda$.

We prove \eqref{fk-stop} by induction on the number of untested edges. It holds for $\nu_0$ by deletion. At $t_*$ either we have
equality in the constraint or $t_*=1$, in which case we use induction
after contraction. Both sides of the bound are affine in $t$, so it
holds also for $\nu$, which lies between $\nu_0$ and $\nu_{t_*}$.

Thus $\phi[UV]\le\lambda b+ca/\lambda$. FKG gives $ab\le c$ and
$ac\le b$, by concatenating the corresponding connections. The choice
$\lambda=\sqrt{ca/b}$ therefore belongs to $[a,1]$ and gives
$\phi[UV]\le 2\sqrt{abc}$.

\smallskip\noindent
\emph{A set of sources.}
Order the vertices of $A$. Explore the entire cluster of the first
remaining vertex of $A$ and remove it, repeating until none remain.
Let $a_i,b_i$ be the conditional probabilities just before step $i$ that
the next cluster contains $x,y$, respectively. Use zero for a vertex
already removed and for steps after termination. The remaining law is
free, so its two-point function is bounded by the original one. Applying
the singleton bound conditionally and then Cauchy--Schwarz gives
\[
 \phi(x\go y,\,x\go A)
 \le 2\sqrt{c}\,\E_\phi\sum_i\sqrt{a_i b_i}
 \le 2\sqrt{c\,\Big(\E_\phi\sum_i a_i\Big)\Big(\E_\phi\sum_i b_i\Big)}.
\]
The two expectations are $\phi(x\go A)$ and $\phi(y\go A)$ since each cluster
is explored at most once. This proves \eqref{three}. If $A$ separates
$x$ and $y$, the left-hand side is $\phi(x\go y)$, giving \eqref{separator}.
\end{proof}

\begin{proposition}\label{p:free}
For every integer $R\ge0$,
\begin{equation}\label{lower}
               \pif(R)\ge\frac{1}{2}\sqrt{g(2R+2)} .
\end{equation}
\end{proposition}

\begin{proof}
The plane $A=\{u\in\Z^3:u_1=R+1\}$ separates $0$ and $y=(2R+2)\uu_1$.
By \eqref{separator} and symmetry,
\[
 g(2R+2)\le4\piz(0\go A)\piz(y\go A)
          =4\piz(0\go A)^2\le4\pif(R)^2.\qedhere
\]
\end{proof}

Since $g$ is nonincreasing, its lower and upper decay exponents
are unchanged along even radii. Thus \eqref{lower} gives
$\lowf\le(1+\etal)/2$ and $\highf\le(1+\etau)/2$.

\subsection{An inequality on finite graphs}\label{s:graph-many}

Recall that $\joint(K)$ is the event that a single cluster contains
all vertices of $K$. We allow upper bounds on the pair probabilities
as input. During the exploration these probabilities change, but we can
keep them within a constant factor of their original upper bounds.

\begin{proposition}\label{p:graph-many}
Let $\phi$ be free FK-Ising on a finite graph and order the distinct
vertices of $K=\{x_1,\ldots,x_k\}$ arbitrarily, with $k\ge2$.
Let $a_{ij}=a_{ji}>0$ with $a_{ii}=1$ and assume that
$\phi(x_i\go x_j)\le M a_{ij}^2$ for some $M\ge1$. Put
\[
 b_j=\max_{1\le i,\ell<j}\frac{a_{ij}a_{\ell j}}{a_{i\ell}}
 \qquad(3\le j\le k).
\]
Then
\begin{equation}\label{graph-many}
 \phi(\joint(K))\le C_k(M)\, a_{12}^2\prod_{j=3}^k b_j .
\end{equation}
\end{proposition}

For positive pair probabilities take $a_{ij}=\sqrt{\phi(x_i\go x_j)}$.
By FKG, $a_{\ell j}\ge a_{i\ell}a_{ij}$, so the diagonal terms $a_{ij}^2$
can be dropped from the maximum. In particular for $k=3$ we recover
the product in \eqref{three} up to a constant.

\begin{proof}[Proof of Proposition~\ref{p:graph-many}]
Induct on $k$, starting with $C_2(M)=M$. Set $S=K\setminus\{x_k\}$ and
\[
 B=C_{k-1}(M+1)\,a_{12}^2\prod_{j=3}^{k-1}b_j .
\]
If $2M b_k\ge1$, induction gives $\phi(\joint(K))\le\phi(\joint(S))\le B\le 2M b_k B$.
Otherwise explore the cluster of $x_k$ as in Section~\ref{s:free}.
For the reached set $H$ and remaining law $\nu$ impose the constraints
\[
 m_i:=\nu(x_i\go H)\le\lambda_i:=\frac{a_{ik}^2}{2b_k}
 \qquad(1\le i<k).
\]
Initially $m_i\le 2M b_k\lambda_i$. While all constraints hold, no
target has been reached since $\lambda_i\le1/2$. Our choice of $b_k$
ensures that $m_i m_\ell\le a_{i\ell}^2/4$. Thus \eqref{fk-cov} gives
\[
 \nu(x_i\go x_\ell)\le \phi(x_i\go x_\ell)+m_i m_\ell
                    \le (M+1)a_{i\ell}^2 .
\]
After contraction of $H$ the remaining law is free on the resulting
graph. Induction therefore gives $\nu(\joint(S))\le B$.

We claim that whenever all constraints hold,
\[
 \nu(x_i\go H\text{ for every }i<k)\le B\sum_{i<k}m_i/\lambda_i .
\]
This follows from the preceding bound if a constraint is tight, and the
left side vanishes if there are no edges left to test. Otherwise vary the
open probability of the next edge as in the proof of \eqref{fk-stop}.
By FKG all $m_i$ are nondecreasing. At zero use induction on the number
of untested edges after deletion. At the last admissible probability
either a constraint is tight or the probability is one and we use
induction after contraction. Affinity gives the claim in between.
Initially the right side is at most $2M(k-1)b_k B$, as desired.
\end{proof}

\section{Comparison with free fluctuations}\label{s:proof}

\subsection{Motivation and the two estimates}\label{s:motivation}

Let $\mu_0$ be the infinite-volume free spin law at zero field.
For a nonempty finite set $I$ put $\block I=|I|^{-1}\sum_{x\in I}\sigma_x$.
One way to produce a positive mean in $I$ is to sample from $\mu_0$
and reverse all spins whenever $\block I<0$. The new mean of $\block I$ is
$\mu_0(|\block I|)$, and the probability of any event increases by at
most a factor of two, since its preimage lies in the union of the event
and its spin flip. How much larger a mean can a distant plus boundary
produce?

To identify the scale of this comparison, put $\chi_r=\sum_{x\in\Lambda_r}G(x)$.
The sliding-scale infrared bound \cite[Theorem~5.6]{AD}, refining
\cite{FSS}, states that
\begin{equation}\label{slide}
             \chi_R/R^2\lesssim\chi_r/r^2\qquad(1\le r\le R).
\end{equation}
In the free state the mean is zero and
\begin{equation}\label{blockvar}
 \Var_{\mu_0}(\block{\Lambda_r})=
 \frac{\sum_{z\in\Lambda_{2r}}G(z)|\Lambda_r\cap(\Lambda_r-z)|}{|\Lambda_r|^2}
 \asymp\frac{\chi_r}{|\Lambda_r|}.
\end{equation}
Indeed the overlap is at least $|\Lambda_r|/8$ for $|z|\le r$ and
$\chi_{2r}\lesssim\chi_r$. For any nonnegative linear combination $Y$ of
spins, Lebowitz's inequality \cite{Leb} gives $\mu_0(Y^4)\le3\mu_0(Y^2)^2$.
Hence by H\"older,
\begin{equation}\label{leb}
             \tfrac13\mu_0(Y^2)\le\mu_0(|Y|)^2\le\mu_0(Y^2).
\end{equation}
Now take $I=\Lambda_L$ and impose plus boundary conditions on
$\partial\Lambda_{4L}$.
Since $x+\Lambda_{3L}\subseteq\Lambda_{4L}\subseteq x+\Lambda_{5L}$
for $x\in I$, boundary comparison gives
\begin{equation}\label{mean}
        \piw(5L)\le\muplus(\sigma_x)\le\piw(3L).
\end{equation}
Removing the boundary field increases the covariance of each pair
\cite[Corollary~1.3]{DSS}. Adding back the exterior edges by Griffiths'
inequalities \cite{KS} gives
$\Var_{\muplus}(\block I)\le\Var_{\mu_0}(\block I)$.

We can now test whether the boundary produces a magnetization much
larger than the free fluctuation. Take
\begin{equation}\label{sameevent}
 v=\piw(5L),\qquad E=\{\block{\Lambda_L}\ge v/2\}.
\end{equation}
The free mean is zero, while the plus mean is at least $v$. Hence
Chebyshev's inequality and \eqref{blockvar} give
\begin{equation}\label{typical}
      \mu_0(E)+\muplus(E^{\mathrm c})\lesssim\frac{\chi_L}{L^3v^2}.
\end{equation}
If $v$ is large compared with the free fluctuation, the boundary must
turn a rare event into a typical one. How much can the probability
increase, and how rare was the event to begin with?

The two estimates involve a sum over the square
$F_r=\Lambda_r\cap\{x_3=0\}$ and a sum over the cube, respectively.
Write
\begin{equation}\label{shells}
 P_r=\sum_{x\in F_r}G(x)\asymp\sum_{j=1}^r jg(j),\qquad
 \cB(r)=\sum_{x\in\Lambda_r}G(x)^2\asymp\sum_{j=1}^r (jg(j))^2 .
\end{equation}
Indeed, use $\ell^1$ shells for the lower bounds and maximum-norm
shells for the upper bounds in \eqref{mms}. In particular
$r^3g(r)\lesssim\chi_r\lesssim rP_r$ and $P_r^2\lesssim r\cB(r)$.
By \eqref{slide}, for $j\ge r$,
\[
 jg(j)\lesssim\chi_j/j^2\lesssim\chi_r/r^2
 \lesssim P_r/r\lesssim\sqrt{\cB(r)/r}.
\]
Summing this bound and its square for $r<j\le R$ gives
\begin{equation}\label{radial}
  P_R/R\lesssim P_r/r,\qquad \cB(R)/R\lesssim\cB(r)/r
  \qquad(1\le r\le R).
\end{equation}

Every influence of the outer boundary on $I$ passes through
$\partial\Lambda_{2L}$. Even if $I$ is also fixed to plus, the mean
on this layer is at most $\piw(L)$. On a square of radius $s$ the
free average spin has fluctuations of order $\sqrt{P_s}/s$, by the
two-dimensional overlap calculation in \eqref{blockvar}. When the
bias is small compared with this fluctuation, the cost per patch
is at most proportional to the square of their ratio.

\begin{proposition}\label{p:surface}
Let $1\le s\le L$. If $s^2\piw(L)^2\le c P_s$ for a sufficiently
small absolute $c>0$, then for all spin events $E$ in $\Lambda_L$,
\begin{equation}\label{surface-refined}
 \muplus(E)\le\exp\!\left(C L^2\piw(L)^2/P_s\right)\mu_0(E).
\end{equation}
In particular, if $\piw(L)\le K\sqrt{g(s)}$ with $K\ge1$, then
\begin{equation}\label{surface}
 \muplus(E)\le 2^{CK^4(L/s)^2}\mu_0(E).
\end{equation}
\end{proposition}

We next bound the probability of the same event in the free state.
To test a magnetization $v$ we look at distances $s$ at which the
two-point function has fallen to order $v^2$ or below. The contribution
of shorter distances is measured by the sum of squared correlations.

\begin{proposition}\label{p:field}
For every $a>0$ there exists $c_a>0$ such that, for all integers
$L,s\ge1$ and $0<v\le1$ with $g(s)\le a v^2$,
\begin{equation}\label{general-tail}
 \mu_0\!\left(\block{\Lambda_L}\ge v/2\right)
 \le \exp\!\left(-c_a\,\frac{L^3v^4}{\cB(s)}\right).
\end{equation}
\end{proposition}

The two propositions are proved in Sections~\ref{s:cut} and~\ref{s:field},
respectively. Both hold without any additional hypothesis on $G$.

\subsection{Proofs of the exponent relations}\label{s:pe}

By Proposition~\ref{p:free} and $\pif\le\piw$ it remains to bound
$\piw$ from above. Recall $v=\piw(5L)$ and
$E=\{\block{\Lambda_L}\ge v/2\}$. The mean in the central cube is
at least $v$, while the bias we have to cancel on the separating
layer is at most $\piw(L)$. We first compare probabilities at radii
where these are of the same order, say $\piw(L)\le K v$ for fixed $K$.

\newcommand{\UB}{\eqref{ub}}
\emph{Why the volume wins.}
Suppose for a moment that the bubble bound \UB{} holds, so that
$\cB(s)\lesssim s^3g(s)^2$ for all $s\ge1$.
Then $\chi_s/s^3\asymp P_s/s^2\asymp g(s)$ by \eqref{shells} and
Cauchy--Schwarz. Choose $s$ so that $\sqrt{g(s)}\asymp v$. Such an $s$
exists since $g$ decreases to zero and $g(s+1)\ge g(1)g(s)$ by
Griffiths' inequality. The magnetization we are asking for is now of
the size of one free block fluctuation, both on a square and in a cube.

If $L/s$ is large, \eqref{slide} gives
$\chi_L/L^3\lesssim(s/L)v^2$, so the plus boundary makes $E$ likely
by \eqref{typical}. It can increase the probability by at most a
constant factor per square of radius $s$ on the separating layer.
In the free state the exponent is at least proportional to the number
of cubes of radius $s$. Indeed, $v^4/\cB(s)\gtrsim s^{-3}$, so
Proposition~\ref{p:field} gives $\mu_0(E)\le\exp(-c(L/s)^3)$. Combining
this with Proposition~\ref{p:surface} gives
\[
 \tfrac12\le\muplus(E)
 \le e^{C_K(L/s)^2}\mu_0(E)
 \le \exp\!\left(C_K(L/s)^2-c(L/s)^3\right).
\]
Consequently $L\lesssim_K s$.

\emph{How to dispense with \UB.}
The same comparison works if we measure the free fluctuation on a
square directly and keep the cost per cube in \eqref{general-tail}.
When $v$ is of order $\sqrt{P_s}/s$, the exponent per cube becomes
\[
                 \frac{s^3v^4}{\cB(s)}
                   \asymp\frac{P_s^2}{s\cB(s)} .
\]
By \eqref{shells}, $P_s$ sums the weights $jg(j)$ of the successive
shells and $\cB(s)$ sums their squares, up to constants. If the weight
were evenly distributed over just $m$ of the $s$ shells, this factor
would be of order $m/s$. We need to track this possible loss only at
the radii used to read off the exponents.

More precisely, how far away can a plus boundary be and still produce
at the origin a magnetization as large as the free fluctuation on a
square of radius $r$? We will prove, uniformly in $r\ge1$ as $N\to\infty$,
\begin{equation}\label{reach}
 \piw(N)\ge\frac{\sqrt{P_r}}r
 \quad\Longrightarrow\quad
 \frac Nr\le N^{o(1)}\,\frac{r\cB(r)}{P_r^2}.
\end{equation}

\begin{proof}[Proof of Theorem~\ref{t:arms}]
\emph{Choosing the size of a patch.}
Let $L$ be large and $\piw(L)\le K v$ with $v=\piw(5L)$.
To use as few patches as possible, take the largest square on which
the free fluctuation still dominates the bias by a large constant.
Thus for a sufficiently large absolute $A$ take
\[
              s=\max\{j\ge1:P_j/j^2\ge A\piw(L)^2\}.
\]
The set is nonempty since $\piw(L)\to0$ by \cite{ADS}, and finite
since $P_j\lesssim j$ by \eqref{radial}. By maximality and
$P_s\le P_{s+1}$,
\[
           g(s)\lesssim P_s/s^2\asymp\piw(L)^2\asymp_K v^2 .
\]
This gives the hypothesis of Proposition~\ref{p:field}, while the choice
of $A$ gives that of \eqref{surface-refined} whenever $s\le L$.

It is enough to consider $L/s$ large compared with a constant depending
on $K$. Indeed, by \eqref{slide},
\[
 \frac{\chi_L}{L^3}\lesssim\frac{s}{L}\frac{\chi_s}{s^3}
         \lesssim\frac{s}{L}\frac{P_s}{s^2}\lesssim_K\frac{s}{L}v^2,
\]
so \eqref{typical} gives $\muplus(E)\ge1/2$ in this case.
Applying both estimates to this same event yields
\[
 \tfrac12\le\muplus(E)
 \le \exp\!\left(C\frac{L^2\piw(L)^2}{P_s}\right)\mu_0(E)
 \le \exp\!\left(C(L/s)^2-c_K(L/s)^3\frac{P_s^2}{s\cB(s)}\right).
\]
Taking logarithms and dividing by $(L/s)^2$ gives
\begin{equation}\label{match-free}
                    \frac Ls\lesssim_K\frac{s\cB(s)}{P_s^2}.
\end{equation}
This also holds for bounded $L/s$ since $P_s^2\lesssim s\cB(s)$.

\emph{From the chosen patch to a prescribed square.}
So far the boundary has determined the patch radius $s$. To use
a sequence of radii along which $g$ decays slowly, we must be able
to prescribe the radius $r$ ourselves. Suppose that
$\piw(N)\ge\sqrt{P_r}/r$ and $L\le N$. The square of radius $r$
then fluctuates too little to qualify for our choice of patch.
The same holds for every larger square, since for $j\ge r$,
\[
 \frac{P_j}{j^2}\lesssim\frac rj\frac{P_r}{r^2}
 \le\piw(N)^2\le\piw(L)^2
\]
by \eqref{radial}. Hence $s\le r$ for $A$ large enough. As
$s/P_s\lesssim r/P_r$ by \eqref{radial} and $\cB(s)\le\cB(r)$, we obtain
\[
 L\lesssim_K (s/P_s)^2\cB(s)\lesssim(r/P_r)^2\cB(r).
\]

It remains to find $L\le N$ with $\piw(L)\le K\piw(5L)$ close to
$N$ on the logarithmic scale.
If moving the boundary out by a factor of five always reduced the mean
by a very large factor, iteration would contradict a polynomial lower
bound on $\piw$. We use the following estimate, which also controls
the size of $P_r$.
By Duminil-Copin and Panis \cite[Theorem~1.3, (1.13)]{DP} at criticality,
\begin{equation}\label{dp}
 1\lesssim g(r)(\chi_{4r}+rP_{4r})\lesssim g(r)\,rP_r .
\end{equation}
Here the critical length is infinite by sharpness \cite{DT}, and we
used \eqref{shells} and \eqref{radial}. Since $P_r\lesssim r$, this gives
$g(r)\gtrsim r^{-2}$ and hence $\piw(n)\ge\pif(n)\gtrsim n^{-1}$ by
\eqref{lower}. For fixed $\eps\in(0,1)$ the interval $[N^{1-\eps},N]$
contains $(\eps+o(1))\log_5 N$ powers of five. The product of the ratios
$\piw(L)/\piw(5L)$ over these radii telescopes to at most $CN$.
At least one ratio is therefore bounded by a constant $K(\eps)$.
For this choice of $L$ we have $N^{1-\eps}\lesssim_\eps r^2\cB(r)/P_r^2$.
Since $\eps$ is arbitrary, this proves \eqref{reach}.

To use \eqref{reach}, note first that $\sqrt r\lesssim P_r$ by
\eqref{dp} and $r^2g(r)\lesssim P_r$. Also $r^{-2}\lesssim g(r)\lesssim r^{-1}$,
so $0\le\etal\le\etau\le1$. Summing $jg(j)\le j^{-\etal+o(1)}$ gives
$P_r\le r^{1-\etal+o(1)}$. Comparing the two bounds on $P_r$ shows
that $\etal\le1/2$, and substituting the upper bound into \eqref{dp}
gives $\etau\le1-\etal$.

\emph{A sequence of radii for $\highw$.}
It suffices to find a sequence on which the loss $r\cB(r)/P_r^2$
is subpolynomial. We want the outer shells themselves to supply the
full power $r^{1-\etal}$ in the surface sum. Since they contribute at
least a constant times $r^2g(r)$, we choose $r\to\infty$ with
$g(r)=r^{-1-\etal+o(1)}$. Along this sequence \eqref{shells} gives
\[
 P_r=r^{1-\etal+o(1)},\qquad
 \cB(r)\le r^{1-2\etal+o(1)},\qquad
 \frac{r\cB(r)}{P_r^2}=r^{o(1)} .
\]
Move the boundary out to $N=\lceil r^{1+\eps}\rceil$. The ratio $N/r$
now exceeds the right-hand side of \eqref{reach}, so
\[
 \piw(N)<\frac{\sqrt{P_r}}r=r^{-(1+\etal)/2+o(1)}.
\]
Thus $\highw\ge(1+\etal)/(2(1+\eps))$. Letting $\eps\downarrow0$
gives $\highw\ge(1+\etal)/2$. The other
inequalities in \eqref{arms} follow from \eqref{lower} and $\pif\le\piw$.

\emph{A bound at every radius for $\loww$.}
Now we must control the arm at every large $N$. We reverse the choice
of scales. Fix $N$ and enlarge the square until its free fluctuation
first drops below the magnetization we observe,
\[
 r=\min\{j\ge1:\sqrt{P_j}/j\le\piw(N)\}.
\]
This radius tends to infinity by \cite{ADS}. At the first crossing
$\sqrt{P_r}/r\le\piw(N)<\sqrt{P_{r-1}}/(r-1)\le\sqrt{P_r}/(r-1)$.
Hence \eqref{reach} gives
\begin{equation}\label{matched-plane}
 \piw(N)^2\asymp P_r/r^2,\qquad
 N\piw(N)^2\le N^{o(1)}\frac{\cB(r)}{P_r}.
\end{equation}
Since $P_r\lesssim r$, we also have $r\lesssim\piw(N)^{-2}\lesssim N^2$.

At this radius the outer shells might contribute very little to $P_r$. How
large can the sum of squares be for a given sum? For $j\le r$ each
weight $jg(j)$ is bounded by $j^{-\etal}r^{o(1)}$. For the first $t$
shells we can sum the squares of these individual bounds. On the
remaining shells we can do better by bounding only one factor by
$t^{-\etal}r^{o(1)}$ and summing the other to at most $CP_r$. Thus
for any $t\ge1$,
\[
 \frac{\cB(r)}{P_r}
 \le r^{o(1)}
 \left(\frac{\sum_{j\le\min(t,r)}j^{-2\etal}}{P_r}+t^{-\etal}\right)
 \le r^{o(1)}\left(\frac{t^{1-2\etal}}{P_r}+t^{-\etal}\right).
\]
For $\etal=1/2$ the logarithm is absorbed in $r^{o(1)}$.
The two terms balance when $t^{1-\etal}=P_r$. In other words, we
sum the individual bounds up to the distance where they could account
for the whole surface sum. With this choice \eqref{matched-plane} gives
\begin{equation}\label{plane-power}
              N\piw(N)^2\le N^{o(1)}P_r^{-\etal/(1-\etal)} .
\end{equation}

A larger surface sum gives a stronger bound. We have two lower bounds
on this sum. The outer shells give
$P_r\gtrsim r^2g(r)\ge r^{1-\etau-o(1)}$, while
\eqref{dp} gives $P_r\gtrsim\sqrt r$ even if $g(r)$ is very small.
Thus for either $q=\etau$ or $q=1/2$ we have $P_r\ge r^{1-q-o(1)}$.
Substituting $r\asymp\sqrt{P_r}/\piw(N)$ from \eqref{matched-plane} gives
\[
 P_r\ge\piw(N)^{-2(1-q)/(1+q)+o(1)} .
\]
By \eqref{plane-power},
$N\piw(N)^{2-2\etal(1-q)/((1-\etal)(1+q))}\le N^{o(1)}$.
Taking logarithms gives
\[
 \loww\ge\frac{(1+q)(1-\etal)}{2(1+q-2\etal)}
       =\frac{1+\etal}{2}-\frac{\etal(q-\etal)}{1+q-2\etal}.
\]
The two choices of $q$ give exactly \eqref{onesided}.
\end{proof}

\begin{proof}[Proof of Corollary~\ref{cor:match}]
Under \eqref{power} the first bound in \eqref{onesided} closes the gap
in \eqref{arms}, giving $\rf=\rw=\rho:=(1+\eta)/2$. To identify the isotherm, recall that a field $h$ weights a box of
total spin $S$ by $e^{hS}$. We therefore match $h$ to the reciprocal
of the typical total spin. By \eqref{blockvar} and \eqref{leb} this spin
has size $r^{3-\rho+o(1)}$, so at the level of powers we take
$r=\lfloor h^{-1/(3-\rho)}\rfloor$. We have
$\chi_r=r^{3-2\rho+o(1)}$ and $\cB(r)\le r^{3-4\rho+o(1)}$ since
$\rho\le3/4$. The lower bound \eqref{mag-lower} and the upper bound
\eqref{window} with $\lambda=1$ therefore give
\[
 m(h)=r^{-\rho+o(1)}=h^{\rho/(3-\rho)+o(1)}.\qedhere
\]
\end{proof}

\subsection{Fixed-scale comparisons and annulus crossings}\label{s:sharp}

The bound $\piw(R)\lesssim\sqrt{g(R)}$ in Proposition~\ref{p:sharp}
also yields a comparison of the joint laws of all spins in $\Lambda_R$.
Let $\mu_{\Lambda_{4R}}^+$ be the zero-field spin law in $\Lambda_{4R}$
with plus boundary conditions and let $\mathcal F_{\Lambda_R}$ be
the $\sigma$-field generated by the spins in $\Lambda_R$.

\begin{proposition}\label{p:law}
Assume \eqref{ub}. There is a constant $C<\infty$ such that for every $R\ge1$,
\[
 \mu_{\Lambda_{4R}}^+(E)\le C\mu_0(E)
 \qquad (E\in\mathcal F_{\Lambda_R}).
\]
\end{proposition}

We first prove Proposition~\ref{p:sharp} and then deduce Proposition~\ref{p:law}.
Corollary~\ref{c:scale} then relates the magnetization induced by a plus
boundary to the free fluctuation at the same scale. The implicit
constants may depend on the constant in \UB.
By \eqref{shells} and Cauchy--Schwarz,
$\chi_r\asymp rP_r\asymp r^3g(r)$ and $\cB(r)\asymp r^3g(r)^2$
under \UB. Hence
\begin{align}
 \mu_0(|\block{\Lambda_r}|)&\asymp
         \sqrt{\Var_{\mu_0}(\block{\Lambda_r})}\asymp\sqrt{g(r)},\label{unit}\\
 (R/r)^{1/2}&\lesssim\sqrt{g(r)/g(R)}
                    \lesssim(R/r)^{3/4}\qquad(1\le r\le R).
 \label{powers}
\end{align}
The first line follows from \eqref{blockvar} and \eqref{leb}.
The two bounds in \eqref{powers} follow respectively from
\eqref{slide} and $\cB(r)\le\cB(R)$. In particular $G(x)\asymp g(|x|)$.

For the rest of this section put $h_R=(R^3\sqrt{g(R)})^{-1}$, the field
in Proposition~\ref{p:sharp}.

\begin{proof}[Proof of Proposition~\ref{p:sharp}]
We first prove $\piw(R)\lesssim\sqrt{g(R)}$. Fix $K\ge1$ and suppose
that $R$ is large and $\piw(R)\le K\piw(5R)$. In the proof of
\eqref{match-free}, applied with $L=R$, we chose the largest $s$ for
which $P_s/s^2\ge A\piw(R)^2$, with $A$ a large absolute constant.
Under \UB{} the ratio $s\cB(s)/P_s^2$ is bounded, so \eqref{match-free}
gives $R\lesssim_K s$. By the choice of $s$ and \eqref{powers},
\[
 \piw(R)^2\asymp P_s/s^2\asymp g(s)\lesssim_K g(R).
\]
Monotonicity and \eqref{powers} give the same bound at $5R$.
If instead $\piw(R)>K\piw(5R)$, then
\[
 \frac{\piw(5R)}{\sqrt{g(5R)}}\le\frac C K\frac{\piw(R)}{\sqrt{g(R)}} .
\]
Choose $K>C$. Induction on powers of five bounds the ratio there,
and monotonicity and \eqref{powers} extend the bound to all radii.
Proposition~\ref{p:free} and \eqref{powers} give the matching lower
bound $\pif(R)\gtrsim\sqrt{g(2R+2)}\asymp\sqrt{g(R)}$.

At the field $h_R$ the two terms in the minimum in
\eqref{mag-lower} are comparable since $\chi_R\asymp R^3g(R)$.
Combining this lower bound with \eqref{window} at $r=R$ and
$\lambda=1$ gives
\begin{equation}\label{sharp}
 \sqrt{g(R)}\asymp h_R\chi_R
 \lesssim m(h_R)
 \lesssim (h_R\cB(R))^{1/3}+\sqrt{g(R+1)}
 \lesssim\sqrt{g(R)} .\qedhere
\end{equation}
\end{proof}

\begin{proof}[Proof of Proposition~\ref{p:law}]
By Proposition~\ref{p:sharp}, $\piw(R)\le K\sqrt{g(R)}$ for a fixed
$K\ge1$. Thus we may take $s=L=R$ in \eqref{surface}. For $I=\Lambda_R$,
\begin{equation}\label{local}
 \max_{\xi\in\{-1,1\}^I}
 \frac{\mu_{\Lambda_{4R}}^+(\sigma_I=\xi)}{\mu_0(\sigma_I=\xi)}
 =\frac{\mu_{\Lambda_{4R}}^+(\sigma_I\equiv+1)}
        {\mu_0(\sigma_I\equiv+1)}
 \le 2^{CK^4}.
\end{equation}
The equality follows from \eqref{density}. Summing over the
configurations in any $E\in\mathcal F_I$ gives the result.
\end{proof}

By \eqref{local}, the ratio in Proposition~\ref{p:law} is largest
when $E$ is the event that all spins in $\Lambda_R$ are plus.
For a related two-sided comparison across a sufficiently large gap
see \cite[Theorem~14.4]{HuaCFT}.

\begin{corollary}\label{c:scale}
Assume \UB. Then for $I=\Lambda_L$, uniformly in $L\ge1$,
\begin{equation}\label{sign}
 \muplus(\block I)\asymp\muplus(|\block I|)
        \asymp\mu_0(|\block I|)\asymp\sqrt{g(L)} .
\end{equation}
Moreover,
\begin{equation}\label{endpoints-ub}
 \tfrac12\le\loww=\lowf=\frac{1+\etal}{2}
 \le\frac{1+\etau}{2}=\highw=\highf\le\tfrac34 .
\end{equation}
\end{corollary}

\begin{proof}
By \eqref{mean}, Proposition~\ref{p:sharp} and \eqref{powers},
$\muplus(\block I)\ge\piw(5L)\gtrsim\sqrt{g(L)}$.
Integrating the probability bound in Proposition~\ref{p:law} over
the events $\{|\block I|>t\}$ gives
$\muplus(|\block I|)\le C\mu_0(|\block I|)$. Together with
\eqref{unit} this proves \eqref{sign}. In particular, spin-flip
symmetry gives
\[
 \muplus(\block I)\le\int_0^1\muplus(\block I>t)\,\dd t
              \le \tfrac C2\mu_0(|\block I|).
\]
Taking lower and upper limits of the logarithmic decay rates in
Proposition~\ref{p:sharp} gives the equalities in \eqref{endpoints-ub}.
The endpoint bounds follow from \eqref{powers} with $r=1$.
\end{proof}

The volume exponent in Proposition~\ref{p:field} is sharp in this regime.
Indeed, if $1\le s\le L$ and $\sqrt{g(s)}\le v\le \min\{1,C_0\sqrt{g(s)}\}$, then
\begin{equation}\label{sharp-tail}
       -\log\mu_0(\block{\Lambda_L}\ge v/2)\asymp_{C_0}(L/s)^3.
\end{equation}
Proposition~\ref{p:field} gives the lower bound on the negative logarithm.
For the remaining direction partition $\Lambda_L$ into $O_{C_0}((L/s)^3)$
boxes of $\ell^1$-diameter at most $\eps s$, using singletons if
$\eps s<1$. By \eqref{mms} and \eqref{powers}, for $\eps=\eps(C_0)$
small enough the average spin $Y$ in each box has $\mu_0(Y^2)\ge v^2$.
By symmetry, Paley--Zygmund applied to $Y^2$ and \eqref{leb},
$\mu_0(Y\ge v/2)\ge(1-1/4)^2/6=3/32$. The FKG inequality \cite{FKG}
bounds the probability of all these increasing events from below by the
product of their probabilities.

If $\log m(h)/\log h$ has a limit, write it as $1/\delta$. Then
\[
 R^{-3}=h_R\sqrt{g(R)}\asymp h_R m(h_R)
                     =h_R^{1+1/\delta+o(1)}.
\]
It follows that $g(R)=R^{-6/(\delta+1)+o(1)}$. The bounds in
\eqref{powers} exclude a zero or infinite limit for $\log m(h)/\log h$.
Together with Corollary~\ref{cor:match} and \eqref{endpoints-ub} this shows that existence of any
one of $\eta,\rf,\rw,\delta$ implies existence of all four.

\smallskip\noindent
\emph{Strict powers and annulus crossings.}
The bubble bound itself gives a strict improvement at one endpoint.
There exists $\gamma>0$ such that
\begin{equation}\label{strictbubble}
             \cB(r)/\cB(R)\lesssim (r/R)^\gamma
                       \qquad(1\le r\le R).
\end{equation}
Indeed $\Lambda_R\setminus\Lambda_{\lfloor R/2\rfloor}$ contains at
least $cR^3$ sites of $\ell^1$-norm at most $R$. By \eqref{mms} and \UB,
these contribute at least a fixed fraction of $\cB(R)$. Iteration
gives \eqref{strictbubble}. In particular
$1\lesssim R^{-\gamma}\cB(R)\lesssim R^{3-\gamma}g(R)^2$,
so $\highf=\highw<3/4$ in \eqref{endpoints-ub}.

For the remaining results in this section we use \UB{} as in
\cite[Theorem~5.1, (5.1) and (3.9)]{HuaCFT}. To improve the other
endpoint we use Huang's stronger estimate
\cite[(3.9) and (7.1)]{HuaCFT}. For some $\eps>0$ and all $1\le r\le R$,
\begin{equation}\label{relative}
 \left(\frac rR\right)^{3/2-\eps}\lesssim\frac{g(R)}{g(r)}
                  \lesssim\left(\frac rR\right)^{1+\eps}.
\end{equation}
See also \cite[Theorem~A]{Wan} and \cite[Section~8]{Hub}.
The upper bound in \eqref{relative} gives
the strict lower bound on $\lowf$ and $\loww$. Thus
\begin{equation}\label{endpoints}
 \tfrac12<\lowf=\loww=\frac{1+\etal}{2},\qquad
 \highf=\highw=\frac{1+\etau}{2}<\tfrac34 .
\end{equation}

The corresponding infinite-volume annulus estimate is
\begin{equation}\label{finitearm}
 \piz(\Lambda_r\go\partial\Lambda_R)\asymp\sqrt{g(R)/g(r)}
                                      \qquad(0\le r\le R).
\end{equation}
For the lower bound see Appendix~\ref{s:cap}. For the upper bound,
$r=0$ follows from Proposition~\ref{p:sharp}. For $r\ge1$ wire each of
$\Lambda_r$ and $\partial\Lambda_R$ separately. The resulting
connection probability is the spin correlation of the two wired sets
and is bounded by $C\sqrt{g(R)/g(r)}$ by
\cite[Lemma~14.7, (14.15) and (3.9)]{HuaCFT}, with outer radius $R+1$.
For bounded scale ratios use the trivial upper bound. Thus for
$0\le r\le s\le R$,
\[
 \piz(\Lambda_r\go\partial\Lambda_R)
 \asymp\piz(\Lambda_r\go\partial\Lambda_s)\,
          \piz(\Lambda_s\go\partial\Lambda_R).
\]

\subsection{Connections among finitely many points}\label{s:many}

We prove Theorem~\ref{t:many}. For this and the next two subsections let
$\phi=\piz$. Recall from \eqref{mms}, \eqref{powers} and
Proposition~\ref{p:sharp} that
\[
 G(x)\asymp g(|x|),\qquad \pif(r)\asymp\piw(r)\asymp\sqrt{g(r)} .
\]
We prove the upper bound for every $k$ first. In the induction for the
lower bound, a second moment will require the upper bound with two
additional points. For three points Appendix~\ref{s:three-lower} gives
a separate proof under \UB{} using Huang's finite-graph inequality.

\smallskip\noindent
\emph{Adding the points in any order.}
For $K$ as in Theorem~\ref{t:many} put
\[
 F(K)=\sqrt{g(D)}\prod_{j=1}^{k-1}\sqrt{g(L_j)},\qquad F(\{x\})=1 .
\]
At threshold $t$ let $N(t)$ count the components obtained by joining
all pairs in $K$ at distance at most $t$. A minimum spanning tree has
exactly $N(t)-1$ edges longer than $t$. Joining each point to a nearest
predecessor gives another tree, so at least $N(t)-1$ of the $d_i$ exceed
$t$. Each component has diameter at most $(k-1)t$. Only its first point
can have $d_i>(k-1)t$, and $x_1$ incurs no cost. In increasing order,
therefore, $L_j\le d_{(j)}\le(k-1)L_j$. By the scale comparison above,
\begin{equation}\label{ordered-product}
 F(K)\asymp_k \sqrt{g(D)}\prod_{i=2}^k \sqrt{g(d_i)}.
\end{equation}

Start the enumeration with a diameter pair and take $a_{ij}=\sqrt{g(|x_i-x_j|)}$.
If $|x_i-x_j|\le |x_\ell-x_j|$, then $|x_i-x_\ell|\le2|x_\ell-x_j|$
and $a_{i\ell}\gtrsim a_{\ell j}$. Hence $b_j\lesssim \sqrt{g(d_j)}$.
Proposition~\ref{p:graph-many} and free exhaustion give
\begin{equation}\label{many-upper}
 \phi(\joint(K))\lesssim_k g(D)\prod_{j=3}^k \sqrt{g(d_j)}\asymp_k F(K).
\end{equation}
The same bound holds on any finite free FK-Ising graph whose pair
probabilities on the marked sites are bounded by $M g(|x_i-x_j|)$,
with a constant depending also on $M$.

For $d(u,K)=\min_{y\in K}|u-y|$, appending $u$ in \eqref{ordered-product}
gives, when $|K|\ge2$,
\begin{equation}\label{insert-point}
 F(K\cup\{u\})\asymp_k F(K)\,\sqrt{g(d(u,K))}
             \frac{\sqrt{g(\diam(K\cup\{u\}))}}{\sqrt{g(\diam K)}}
 \lesssim_k F(K)\,\sqrt{g(d(u,K))}.
\end{equation}
This includes $u\in K$. We will average this bound using
\begin{equation}\label{many-row}
 \sup_{a\in\Z^3}\frac{1}{|\Lambda_s|}\sum_{y\in\Lambda_s}g(|y-a|)^{j/2}
 \lesssim g(s)^{j/2} \qquad(j=1,2).
\end{equation}
Indeed, sum over shells up to distance $s$ from $a$ using $3j/4<3$
and use monotonicity beyond $s$.

\smallskip\noindent
\emph{The effect of wiring on a close pair.}
In the induction for the lower bound we must control the probability
that two nearby sites reach a distant shell in distinct clusters.
Wiring the shell joins the two clusters, so we estimate the increase
in the two-point function caused by wiring.
For $w\in\Lambda_L(x):=x+\Lambda_L$, let
$G_L^+(x,w)=\av{\sigma_x\sigma_w}_{\Lambda_L(x),0}^+$.
It is the probability that $x,w$ are connected when
$\partial\Lambda_L(x)=x+\partial\Lambda_L$ is wired.
We need the following estimate in units of $g(L)$, which can be much
smaller than the correlation of the pair itself.

\begin{lemma}\label{l:close}
There is a function $\omega(\alpha)\to0$ as $\alpha\downarrow0$ such that,
for $L\ge1$ and $|x-w|\le\alpha L$ with $0<\alpha\le1/2$,
\begin{equation}\label{close}
 0\le G_L^+(x,w)-G(x-w)\le\omega(\alpha)g(L).
\end{equation}
\end{lemma}

\begin{proof}
By Jensen's inequality and Proposition~\ref{p:law}, for every function
$Y$ of the spins in $\Lambda_s$,
\begin{equation}\label{onevar}
 \big|\mu_{\Lambda_{4s}}^+(Y)-\mu_0(Y)\big|^2
 \le\mu_{\Lambda_{4s}}^+\big((Y-\mu_0(Y))^2\big)
 \le C\Var_{\mu_0}(Y).
\end{equation}
We will apply this to the product of the two spins averaged over
translations. It suffices to show that this average is concentrated
in the free state.

For four sites $u,v,a,b$, put
\begin{align*}
 C_{uv;ab}=\Cov_{\mu_0}(\sigma_u\sigma_v,\sigma_a\sigma_b),\qquad 
 P_{uv;ab}=G(u-a)G(v-b)+G(u-b)G(v-a).
\end{align*}
We have $0\le C_{uv;ab}\le P_{uv;ab}$ by Griffiths' and Lebowitz's
inequalities. Huang's uniform pair factorization
\cite[Theorem~7.1]{HuaCFT} gives numbers $q_j\to0$ such that, for $j\ge3$,
\begin{equation}\label{pair-miss}
 C_{uv;ab}\le q_j P_{uv;ab}
 \quad\text{if}\quad \min\{|u-a|,|u-b|\}\ge 2^j|u-v|,\quad u\ne v.
\end{equation}
Indeed let $J$ be minus half the fourth cumulant, the connected mass
in \eqref{four-switch} in the free limit. Then $C_{uv;ab}$ is the sum
of the two products in $P_{uv;ab}$ with $J$ subtracted from each.
Each difference is nonnegative by switching, and its ratio to the
corresponding product is at most $C/(1+j)$ by \cite[Section~7.2, (7.4)]{HuaCFT}.

By translation take $x=0$ and write $w=h$. There is nothing to prove if
$h=0$. Let $s=\lfloor L/8\rfloor$, $Q=\Lambda_{\lfloor s/2\rfloor}$.
For $\alpha$ sufficiently small, $1\le|h|\le\alpha L$ ensures $s\ge2$
and $\theta=|h|/s\le16\alpha$. Thus both spins in each term of
\[
                 Y=\frac1{|Q|}\sum_{u\in Q}\sigma_u\sigma_{u+h}
\]
lie in $\Lambda_s$. Since $\Lambda_{4s}\subseteq\Lambda_L(u)$, domain
comparison with plus boundary gives
$G_L^+(0,h)=G_L^+(u,u+h)\le\mu_{\Lambda_{4s}}^+(\sigma_u\sigma_{u+h})$.
Average over $u$ and apply \eqref{onevar} to find
\begin{equation}\label{close-average}
 0\le G_L^+(0,h)-G(h)
 \le\mu_{\Lambda_{4s}}^+(Y)-\mu_0(Y)\lesssim\sqrt{\Var_{\mu_0}(Y)} .
\end{equation}

Expand the variance as $|Q|^{-2}\sum_{u,a\in Q}C_{u,u+h;\,a,a+h}$.
Each displacement $z=u-a$ occurs at most $|Q|$ times. The corresponding
product bound is $G(z)^2+G(z-h)G(z+h)$. Put
$d=\lceil\sqrt\theta\,s\rceil$. For $|z|\le2d$, use $2xy\le x^2+y^2$
to bound the sum over $z$ by $C\cB(3d)$. For $|z|>2d$ the two sites
$a,a+h$ have distance at least $d$ from $u$. Use \eqref{pair-miss}
with $j=\lfloor\log_2(\theta^{-1/2})\rfloor$, so that $2^j|h|\le d$.
The remaining sum is at most $Cq_j\cB(3s)$. By \eqref{strictbubble},
$d/s\le2\sqrt\theta$ and \UB,
\[
 \Var_{\mu_0}(Y)\lesssim\frac{\cB(3d)+q_j\cB(3s)}{s^3}
       \lesssim(\theta^{\gamma/2}+q_j)g(s)^2=o(g(s)^2).
\]
The error is uniform as $\alpha\downarrow0$. Since $g(s)\asymp g(L)$,
\eqref{close-average} proves \eqref{close} for small $\alpha$.
For the remaining $\alpha\le1/2$, GHS and Griffiths' inequalities
bound the covariance in the plus box by $G(h)$. The product of the
means is at most $\piw(L)\piw(\lfloor L/2\rfloor)\lesssim g(L)$
by Proposition~\ref{p:sharp} and \eqref{powers}.
\end{proof}

Here is the consequence for FK clusters. For an increasing event $A$
depending only on edges not meeting $\Lambda_L(x)$, write
$S_L=\partial\Lambda_L(x)$. Then
\begin{equation}\label{distinct-arms}
 \phi(A,\,x\go S_L,\,w\go S_L,\,x\not\go w)
 \le\phi(A)\big(G_L^+(x,w)-G(x-w)\big).
\end{equation}
Indeed, the event on the left and $A\cap\{x\go w\}$ are disjoint.
Both imply $A$ and connection of the pair after wiring $S_L$,
since a path leaving the box hits $S_L$ from both ends.
By the spatial Markov property and CBC, the union has probability at
most $\phi(A)G_L^+(x,w)$. Subtract the FKG lower bound for
$\phi(A,\,x\go w)$.

We will also use the effect of a wired box on a point outside it.
Let $m_{x,L}(y)$ be the mean at $y$ with $\partial\Lambda_L(x)$ pinned
plus in the full lattice. Equivalently, it is the probability that
$y$ reaches this shell when the shell is wired. By
\cite[Theorem~14.8, (14.19) and (3.9)]{HuaCFT},
\begin{equation}\label{outside-pin}
 m_{x,L}(y)\lesssim g(|y-x|)/\sqrt{g(L)}
 \qquad (L\ge1,\ |y-x|\ge 2(L+1)).
\end{equation}
For exterior sites the pins on the shell have the same effect as pins
on the entire box of radius $L+1$.

\begin{proof}[Proof of Theorem~\ref{t:many}]
By \eqref{ordered-product} and \eqref{many-upper}, it remains to show
$\phi(\joint(K))\gtrsim_k F(K)$. We induct on $k$, starting with
$G(x-y)\asymp g(|x-y|)$. For $k\ge3$ choose a closest pair $x,z$,
put $r=|x-z|$ and $S=K\setminus\{z\}$. Removing either point leaves
diameter at least $D/2$, so \eqref{insert-point} gives
\begin{equation}\label{closest}
 F(S)\asymp_k F(K\setminus\{x\})\asymp_k F(K)/\sqrt{g(r)} .
\end{equation}
For $r<8$, FKG gives $\phi(\joint(K))\ge\phi(\joint(S))G(z-x)\gtrsim_k F(K)$.
Henceforth take $r\ge8$ and $L=\lfloor r/4\rfloor$.

\smallskip\noindent
\emph{Connections outside the box.}
Let $A$ be the event that every point of $K\setminus\{x\}$ reaches
$\partial\Lambda_L(x)$. By stopping paths on first hitting this shell,
$A$ depends only on edges not meeting $\Lambda_L(x)$. We claim that
\begin{equation}\label{exterior-many}
 \phi(A)\lesssim_k F(S).
\end{equation}
Wire the shell, so that $A$ forces all of $K\setminus\{x\}$ to be
connected. For $y,v$ in this set with $r\le |y-x|\le |v-x|$,
\eqref{fk-cov} and \eqref{outside-pin} bound the wired pair probability by
\[
 G(y-v)+m_{x,L}(y)m_{x,L}(v)
 \lesssim g(|y-v|)+g(|v-x|)\lesssim g(|y-v|).
\]
Here $g(|y-x|)\le g(r)\asymp g(L)$ and $|y-v|\le2|v-x|$.
After contracting the shell we can apply \eqref{many-upper} to the
remaining points, first in finite free boxes and then by exhaustion.
This proves \eqref{exterior-many} by \eqref{closest}.

\smallskip\noindent
\emph{Joining the clusters.}
For $0<\alpha\le1/2$ let $B=\Lambda_{\lfloor\alpha L\rfloor}(x)$.
For every $w\in B$, FKG and induction give
\[
 \phi(\joint(S),\,z\go w)\ge\phi(\joint(S))G(z-w)\ge c_k F(S)g(r),
\]
with $c_k$ independent of $\alpha$. If $\joint(K)$ fails on this event,
then $A$ occurs and the clusters of $x,w$ are distinct. Both reach the
shell, since $x$ connects to a second point of $S$ and $w$ connects to
$z$. By \eqref{distinct-arms}, Lemma~\ref{l:close} and
\eqref{exterior-many}, this failure has probability at most
\[
 \phi(A)\omega(\alpha)g(L)\le C_k F(S)\omega(\alpha)g(r).
\]
Fix $\alpha=\alpha(k)$ small enough that this is at most half the
preceding lower bound. We obtain
\begin{equation}\label{auxiliary}
 \phi(\joint(K),\,x\go w)\gtrsim_k F(S)g(r)\asymp_k F(K)\sqrt{g(r)} .
\end{equation}

\smallskip\noindent
\emph{Removing the auxiliary point.}
For $Y=|\cC(x)\cap B|/|B|$, averaging \eqref{auxiliary} gives
$\E_\phi[\1_{\joint(K)}Y]\gtrsim_k F(K)\sqrt{g(r)}$. On the other hand,
\begin{align*}
 \E_\phi[\1_{\joint(K)}Y^2]
 &=\frac{1}{|B|^2}\sum_{w,v\in B}\phi(\joint(K\cup\{w,v\}))\\
 &\lesssim_k\frac{F(K)}{|B|^2}\sum_{w,v\in B}
       \sqrt{g(d(w,K))}\sqrt{g(d(v,K\cup\{w\}))}
 \lesssim_k F(K)g(r) .
\end{align*}
We used \eqref{many-upper} for at most $k+2$ points and
\eqref{insert-point} twice. For the last bound average first in $v$ and
then in $w$, using $\sqrt{g(d(v,M))}\le\sum_{y\in M}\sqrt{g(|v-y|)}$ and
\eqref{many-row}. The radius of $B$ plus one is comparable to $r$ with
constants depending on $k$. This includes the case $B=\{x\}$.
Cauchy--Schwarz gives $\phi(\joint(K))\gtrsim_k F(K)$.
\end{proof}

\subsection{Partitions of the marked points}\label{s:parts}

For critical FK-Ising on $\Z^3$, one can choose two singleton parts
in the maximum appearing in Hutchcroft's inequality
\cite[Theorem~II.3.1]{Hut}.

\begin{corollary}\label{c:split}
For $k\ge3$ and any closest pair $x,z$ in $K$,
\begin{align}
 \phi(\joint(K))^2
 \asymp_k G(x-z)\,\phi(\joint(K\setminus\{x\}))\,\phi(\joint(K\setminus\{z\}))
 \asymp_k \max_{K=A_1\sqcup A_2\sqcup A_3}
       \prod_{i=1}^3\phi(\joint(K\setminus A_i)),\label{many-split}
\end{align}
where the three parts are nonempty.
\end{corollary}

\begin{proof}
The first comparison follows from \eqref{closest} and
Theorem~\ref{t:many}. The partition with singleton parts $\{x\},\{z\}$
gives a lower bound on the maximum. To bound it from above, list the
tree lengths for each set $B$ with the longest length repeated. This
changes the product defining $F(B)$ by at most a constant factor since
the diameter is between the longest length and $(|B|-1)$ times that length.

At threshold $t$ let $n_B$ be the number of lengths in this list greater
than $t$. It equals the number of threshold components of $B$ if there
are at least two, and zero otherwise. For $B_i=K\setminus A_i$ we have
$\sum_i n_{B_i}\ge2n_K$. Indeed, if $K$ has at least two components,
each meets at least two $B_i$, and restriction can only split components.
At most one $B_i$ is connected, since any two intersect and cover $K$.
If one is connected, the component containing it meets all three $B_i$,
offsetting the one count lost in setting $n_{B_i}=0$.
Both lists being compared have $2k$ entries. Sorting and using
monotonicity of $\sqrt{g(r)}$ proves the assertion.
\end{proof}

More generally, for a partition $\mathcal P$ of $K$, write
$\mathcal Q\succeq\mathcal P$ if $\mathcal Q$ is obtained by merging
some blocks, possibly none. Then
\[
 \phi\Big(\bigcap_{B\in\mathcal P}\joint(B)\Big)
 \asymp_k \max_{\mathcal Q\succeq\mathcal P}
                \prod_{B\in\mathcal Q}F(B).
\]
Each coarsening gives a lower bound by FKG and Theorem~\ref{t:many}.
For the upper bound fix the exact partition induced by the clusters.
Expose the cluster of one representative at a time. It must contain its
block and miss all other blocks. The remaining graph has free boundary
and its connection probabilities can only decrease. This bounds the
probability of the exact partition by the product of the block
probabilities, first in finite free boxes and then by exhaustion.
Sum over the finitely many coarsenings.

\subsection{Magnetization and cluster volume}\label{s:geometry}

In the Edwards--Sokal coupling the sign of each cluster is chosen
independently. Its volume in the box is the absolute value of its
contribution to the total spin. We now show that a cluster reaching
distance $R$ has the same characteristic volume as the free fluctuation
of the total spin at that scale. Of the recent three-dimensional
estimates, only \UB{} is needed here. In particular, the upper bound
\eqref{many-upper} suffices for the moment estimates.

\begin{proposition}\label{p:volume}
Let $\cC(0)$ be the cluster of the origin under $\piz$,
$A_R=\{0\go\partial\Lambda_R\}$ and $M_{2R}=|\cC(0)\cap\Lambda_{2R}|$.
Write $v_R=R^3\sqrt{g(R)}=h_R^{-1}$. Then for $R,n\ge1$,
\begin{align}
 \piz(|\cC(0)|\ge v_R)&\asymp m(h_R)\asymp\pif(R)\asymp\sqrt{g(R)},\label{volume}\\
 \piz(|\cC(0)|\ge n)&\asymp m(1/n).\label{all-volume}
\end{align}
For some $c>0$ and each fixed integer $m\ge1$,
\begin{equation}\label{conditional-moments}
 \piz(M_{2R}\ge cv_R\mid A_R)\ge c,\qquad
 \E_{\piz}[M_{2R}^m\mid A_R]\asymp_m v_R^m.
\end{equation}
\end{proposition}

\begin{proof}
By Proposition~\ref{p:sharp},
$\pif(R)\asymp m(h_R)\asymp\sqrt{g(R)}$.
Let $B_R=\Lambda_{2R}\setminus\Lambda_R$ and
$X_R=|\cC(0)\cap B_R|$. Write $\E$ for expectation under $\piz$.
Summing the two-point function gives
\[
 \E X_R\asymp \E M_{2R}\asymp R^3g(R)=\sqrt{g(R)} v_R .
\]
Since $X_R$ vanishes off $A_R$, we have
$\E X_R\le\E[M_{2R}\1_{A_R}]\le\E M_{2R}$, proving the conditional mean estimate.
By \eqref{three} with $A=\{0\}$,
\[
 \E X_R^2
 \le 2\sum_{x,y\in B_R}\sqrt{G(x)G(y)G(x-y)}
 \lesssim R^3 g(R)\sum_{u\in\Lambda_{4R}}\sqrt{G(u)}
 \lesssim \sqrt{g(R)} v_R^2,
\]
where the last sum is $O(R^3\sqrt{g(R)})$ by \eqref{powers}.
Thus $\E[X_R\mid A_R]\asymp v_R$ and $\E[X_R^2\mid A_R]\lesssim v_R^2$.
The conditional probability bound follows by Paley--Zygmund.

For the upper tail at scale $v_R$, use
\[
 \piz(|\cC(0)|\ge v_R)
 \le\pif(R)+v_R^{-1}\E M_{2R}\lesssim \sqrt{g(R)} .
\]
For the reverse bound choose a fixed integer $L$ large enough that
$c v_{LR}\ge v_R$ for all $R$. This is possible since
$v_{LR}/v_R\gtrsim L^{9/4}$. Applying the conditional probability bound
at radius $LR$ gives the lower bound $c\pif(LR)\asymp \sqrt{g(R)}$.

Finally, take the first $R$ with $v_R\ge n$. For $R>1$ we have
$v_{R-1}< n\le v_R$ and $\sqrt{g(R-1)}\asymp \sqrt{g(R)}$. Monotonicity of the
volume tail and of $m$ gives \eqref{all-volume}.

For the remaining moment estimates expand the $m$th power of the
volume and apply \eqref{many-upper} to the origin and the $m$ sites.
List $0$ first and use \eqref{ordered-product}, with $g(0)=1$ for
repetitions. Bound $\sqrt{g(D)}$ by $\sqrt{g(d_2)}$ and sum in reverse
order using \eqref{many-row}, with $j=2$ for the last sum. This gives
$\E_\phi M_{2R}^m\lesssim_m \sqrt{g(R)}\,v_R^m$. Divide by $\pif(R)$
for the upper bound. Jensen's inequality and the conditional mean
give the lower bound.
\end{proof}

By \eqref{all-volume}, existence of the logarithmic decay exponent of
the volume tail is equivalent to existence of $1/\delta$, and the two
limits agree. To pass from $h=1/n$ to general $h\downarrow0$, use
monotonicity at the adjacent reciprocals. This gives another equivalent
condition for the existence of the four exponents in Section~\ref{s:sharp}.

\section{The surface estimate}\label{s:cut}

Let $A$ be the event that all spins on $\partial\Lambda_{4L}$ are plus
and $B$ the analogous event in $I=\Lambda_L$. Put
$S=\partial\Lambda_{2L}$ and $\nu=\mu_0(\,\cdot\mid A\cap B)$.
Since the conditional probability of $A$ is increasing in the spins of
$I$, the spatial Markov property and Bayes' formula give
\begin{equation}\label{density}
 \frac{\muplus(\sigma_I=\eta)}{\mu_0(\sigma_I=\eta)}
 =\frac{\mu_0(A\mid\sigma_I=\eta)}{\mu_0(A)}
 \le\frac{\mu_0(A\cap B)}{\mu_0(A)\mu_0(B)} .
\end{equation}
Equality holds at the all-plus configuration. The logarithm on the
right is the free energy saved by imposing the two sets of pins together.
Fixing $S$ to minus would separate them, at the cost of fixing order
$L^2$ spins. We show that cancelling the positive \emph{mean} at each
site of $S$ already costs at least the entire saving. This allows us
to work with one choice of sign per patch.

\subsection{Separation at fixed means}

Let $\mu_J$ be the zero-field Ising law on a finite graph $(V,E)$
with couplings $J_e\ge0$ in the exponent. We measure the cost of
changing a law by the relative entropy \cite{KL},
$\ent{\rho}{\mu}=\rho(\log(\dd\rho/\dd\mu))$ for $\rho\ll\mu$ and
$+\infty$ otherwise. For $m\in[-1,1]^V$, put
\[
 F_J(m)=\min\{\ent{\rho}{\mu_J}:\rho(\sigma_x)=m_x,\ x\in V\}.
\]
For two independent systems with prescribed means, joining $x$ to $y$
by a weak edge changes the cost to first order by $-J_{xy}m_xm_y$.
In general this is a lower bound on the first-order change.

\begin{lemma}\label{l:remove}
For each edge $xy$, $\partial_{J_{xy}}F_J(m)\ge-m_xm_y$.
In particular $F_J(m)\ge F_{J'}(m)$ if $J'$ is obtained by deleting
edges with $m_xm_y\le0$.
\end{lemma}

\begin{proof}
The product law with means $m$ is feasible. After pinning sites with
$|m_x|=1$, the minimizer $\widehat\rho_J$ has full support, since
mixing in a fraction $\eps$ of this product law would otherwise decrease
the entropy by order $\eps|\log\eps|$. By Lagrange multipliers it is an
Ising law with couplings $J$ and fields of either sign. Strict convexity
and compactness give uniqueness and continuity in $J$. Using the
minimizers before and after a perturbation as trial laws for each other
therefore gives
\[
 \partial_{J_{xy}}F_J(m)
 =\mu_J(\sigma_x\sigma_y)
  -\Cov_{\widehat\rho_J}(\sigma_x,\sigma_y)-m_xm_y\ge-m_xm_y.
\]
Indeed the derivative at a fixed law $\rho$ is
$\mu_J(\sigma_x\sigma_y)-\rho(\sigma_x\sigma_y)$, and the inequality
is Ding--Song--Sun \cite[Corollary~1.3]{DSS}, taking limits for the pins.
Integrate with $m$ fixed.
\end{proof}

\begin{lemma}\label{l:cut}
Let $A,B$ pin two disjoint sets of spins to plus, and let $S$ separate
the sets without meeting either. Write $\mu=\mu_J$,
$\nu=\mu(\,\cdot\mid A\cap B)$ and $h\cdot\sigma=\sum_{z\in S}h_z\sigma_z$.
Then
\begin{equation}\label{cut}
 \log\frac{\mu(A\cap B)}{\mu(A)\mu(B)}
 \le\min_{\rho:\,\rho(\sigma_z)\le0,\ z\in S}\ent{\rho}{\nu}
 =-\log\min_{h\in[0,\infty)^S}\nu(e^{-h\cdot\sigma}).
\end{equation}
\end{lemma}

\begin{proof}
Fix an admissible $\rho\ll\nu$ and let $m_x=\rho(\sigma_x)$.
Every pinned vertex has mean one, so both pinning sets lie in $\{m>0\}$.
Since $S$ separates them and $m_z\le0$ on $S$, each connected component
of $\{m>0\}$ meets at most one of the two pinning sets. Let $J'$ be
obtained by deleting all edges between $\{m>0\}$ and its complement.
The events $A$ and $B$ now depend on disjoint collections of components
and are therefore independent under $\mu_{J'}$.

Every law with means $m$ is supported on $A\cap B$. For a law supported
on an event, the entropy cost is the negative logarithm of its probability
plus the entropy relative to the conditional law. Hence
Lemma~\ref{l:remove} gives
\begin{align*}
 -\log\mu(A\cap B)+\ent{\rho}{\nu}
 &=\ent{\rho}{\mu}\ge F_J(m)\ge F_{J'}(m)\\
 &\ge-\log\mu_{J'}(A\cap B)\\
 &=-\log\mu_{J'}(A)-\log\mu_{J'}(B)
 \ge-\log\mu(A)-\log\mu(B).
\end{align*}
The last inequality follows from Griffiths' inequalities after expanding
each all-plus indicator as a product of factors $(1+\sigma_x)/2$.

To balance the two signs at each positively biased site, tilt $\nu$
by $e^{-h\cdot\sigma}$. With the other coordinates fixed, its normalizer
$Z(h)$ has the form $a e^{-h_z}+b e^{h_z}$. Its minimum for $h_z\ge0$
balances the signs or leaves the field zero if the mean is already
nonpositive. A joint minimum exists since the all-minus configuration
on $S$ has positive probability. At the minimum the tilted law
$\nu_h$ satisfies $\nu_h(\sigma_z)\le0$ and $h_z\nu_h(\sigma_z)=0$ for each $z\in S$.
Thus for every admissible $\rho$,
\[
 \ent{\rho}{\nu}+\log Z(h)
 =\ent{\rho}{\nu_h}-\sum_{z\in S}h_z\rho(\sigma_z)\ge0,
\]
with equality for $\rho=\nu_h$.
\end{proof}

\subsection{One choice of sign per patch}\label{s:per-patch}

\begin{proof}[Proof of Proposition~\ref{p:surface}]
Apply Lemma~\ref{l:cut} in increasing free boxes with $A,B,S$ as in
\eqref{density}. The conditional law on $S$ is unchanged in the limit
by the spatial Markov property. Also $\nu(\sigma_z)\le\piw(L)$ for
$z\in S$, since $z+\Lambda_L$ contains no pins.

Assume first that $s^2\piw(L)^2\le cP_s$. Divide the faces of $S$ into
$O((L/s)^2)$ disjoint patches $Q$, each contained in a translate of
the square $F_s$ after permuting coordinates. Assign edges and corners
only once. For $h\ge0$ on $S$, FKG under $\nu$ gives
\begin{equation}\label{patch-fkg}
 \nu\left(e^{-\sum_{z\in S}h_z\sigma_z}\right)
 \ge\prod_Q\nu\left(e^{-\sum_{z\in Q}h_z\sigma_z}\right).
\end{equation}

Fix a patch $Q$ and put $X=\sum_{z\in Q}h_z\sigma_z$.
By the dual formulation in \eqref{cut}, it suffices to bound
$-\log\nu(e^{-X})$ uniformly in $h$. For any $\rho\ll\nu$,
Jensen's inequality gives
\[
 -\log\nu(e^{-X})\le\ent{\rho}{\nu}+\rho(X).
\]
Thus for each fixed $h$ we need only make the mean of the single
variable $X$ nonpositive at small entropy cost. The auxiliary law
$\rho$ may depend on $h$ and need not make each individual spin
mean nonpositive.

Translate $Q$ into $F_s$. To see the effect of a single choice of sign
on every site of $Q$, average over the centre of the square. For fixed $z\in Q$ all
centres $a=z-w$, $w\in F_s$, belong to $F_{2s}$. The omitted terms
are nonnegative by FKG and symmetry, so
\[
 \frac1{|F_{2s}|}\sum_{a\in F_{2s}}\mu_0(\sigma_z\sgn\block{a+F_s})
 \ge\frac1{|F_{2s}|}\sum_{w\in F_s}\mu_0(\sigma_w\sgn\block{F_s})
 =\frac{|F_s|}{|F_{2s}|}\mu_0(|\block{F_s}|).
\]
Multiplying by $h_z$ and summing gives, by \eqref{blockvar} in two
coordinates and \eqref{leb},
\[
 \mu_0(|X|)\gtrsim \frac{\sqrt{P_s}}s\sum_{z\in Q}h_z,\qquad
     0\le\nu(X)\le\piw(L)\sum_{z\in Q}h_z\le\tfrac12\mu_0(|X|).
\]
Here $c$ is small. Retain the lower half of the law under $\nu$ in
order of $X$, splitting an atom if necessary, and denote this law
by $\nu_-$. The upper half has mean at least $\mu_0(|X|)$ by
stochastic domination and symmetry. Thus $\nu_-(X)\le2\nu(X)-\mu_0(|X|)\le0$.
Jensen's inequality already gives $\nu(e^{-X})\ge1/2$.

When the bias is small it suffices to shift a fraction of the mass.
If $X$ is nonzero, set $\theta=2\nu(X)/\mu_0(|X|)$ and
$\rho=(1-\theta)\nu+\theta\nu_-$. Then $\rho(X)\le0$ and
$|\dd\rho/\dd\nu-1|\le\theta$. Using $\log x\le x-1$, we obtain the
uniform bound
\[
 -\log\nu(e^{-X})\le\ent{\rho}{\nu}
 \le \nu\big((\dd\rho/\dd\nu-1)^2\big)
 \le\theta^2\lesssim s^2\piw(L)^2/P_s .
\]
For $X=0$ this holds directly. Summing over the patches in
\eqref{patch-fkg} and using \eqref{cut} and \eqref{density} proves
\eqref{surface-refined}.

Finally suppose $\piw(L)\le K\sqrt{g(s)}$ and set
$r=\lfloor c_0s/K^2\rfloor$. If $r\ge1$, then
$P_r/r^2\gtrsim\chi_r/r^3\gtrsim(s/r)g(s)$ by \eqref{slide}.
Thus for small $c_0$ we can apply \eqref{surface-refined} at $r$,
obtaining a log density bound of order $(L/r)^2\lesssim K^4(L/s)^2$.
If $r=0$ use $s\lesssim K^2$ and $\mu_0(A)\ge2^{-|\partial\Lambda_{4L}|}$
by FKG. This proves \eqref{surface}.
\end{proof}

\section{The bulk estimate}\label{s:field}

\subsection{The field needed to reach half the threshold}\label{s:bulk-field}

We prove Proposition~\ref{p:field} first on a finite subgraph
$D=(V,E)$ of $\Z^3$ at coupling $\bc$, with free boundary and
zero-field law $\mu$. We may replace $\Lambda_L$ by any nonempty
$I\subseteq V$ and $L^3$ by $|I|$. Put $S_I=\sum_{x\in I}\sigma_x$.
On the event $\{\block I\ge v/2\}$, a field $u>0$ on $I$ multiplies
every configuration weight by at least $e^{u|I|v/2}$. If we can keep
the normalizing factor much smaller, the event must have been rare
at zero field. Write
\[
 \mu_{D,u}=\frac{e^{uS_I}\mu}{\mu(e^{uS_I})},\qquad
 M(u)=\mu_{D,u}(\block I),\qquad M'(u)=|I|^{-1}\Var_{\mu_{D,u}}(S_I).
\]
Choose the field $t>0$ for which $M(t)=v/4$. It exists and is unique
since $M$ increases strictly from zero to one. Up to this field the mean
is at most half the threshold. Thus
\[
 \log\mu(e^{tS_I})=|I|\int_0^t M(u)\,\dd u\le t|I|v/4 ,
\]
and the exponential Markov inequality gives
\begin{equation}\label{tilt}
 \mu(\block I\ge v/2)\le e^{-t|I|v/4}=\exp\!\left(-|I|tM(t)\right).
\end{equation}
It remains to show that reaching $v/4$ requires a field of at least
order $v^3/\cB(s)$. When $\cB(s)$ is of order $s^3v^4$, this is the
reciprocal of the total spin $s^3v$ of one magnetized block.

To bound the magnetization produced by a weak field, we add up the
increments as the field grows by a fixed factor. The relevant derivative
is therefore $uM'(u)$, the response to a change in $\log u$.
We will see that $uM(u)$ is the expected number of field marks per
site of $I$ in the random-current expansion.

\begin{lemma}\label{l:response}
Uniformly in $D,I$, for $u>0$ and integers $R\ge1$,
\begin{equation}\label{suppression}
 0\le uM'(u)\le M(u),\qquad
 uM(u)\le R^{-3}\ \Longrightarrow\
          (uM'(u))^2\lesssim\left(\frac{\cB(R)}{R^3}\right)^{1/4}M(u).
\end{equation}
\end{lemma}

\begin{proof}[Proof of Proposition~\ref{p:field} given Lemma~\ref{l:response}]
First consider any $t>0$ and any integer $R\ge1$ such that
\begin{equation}\label{balance}
                         tM(t)\le R^{-3}.
\end{equation}
Dividing the field by eight doubles the admissible radius. For
$t/8^{j+1}<u\le t/8^j$ we have $uM(u)\le(2^jR)^{-3}$. By
\eqref{suppression} and $\cB(2^jR)\lesssim 2^j\cB(R)$ from \eqref{radial},
\[
 M(t/8^j)-M(t/8^{j+1})
 =\int_{t/8^{j+1}}^{t/8^j}uM'(u)\,\frac{\dd u}{u}
 \lesssim2^{-j/4}\sqrt{M(t)}\left(\frac{\cB(R)}{R^3}\right)^{1/8}.
\]
Summing over $j\ge0$ and using $M(0)=0$ gives
\begin{equation}\label{integrated}
                        M(t)^4\lesssim\cB(R)/R^3 .
\end{equation}

We must relate the radius $R$ selected by the field to the prescribed
radius $s$. If $tM(t)\le1$, take $R=\lfloor(tM(t))^{-1/3}\rfloor$, the
largest radius allowed by \eqref{balance}. Splitting the sum in
\eqref{integrated} at $s$ leaves an error of order $g(s+1)^2$, since
$G(x)\le g(s+1)$ outside $\Lambda_s$. At $M(t)=v/4$ this error could
exceed $M(t)^4$. To make its coefficient small, first shrink the radius
by a factor $\lambda\ge1$. By \eqref{radial} the sum decreases by at
most a factor $C\lambda$, while the number of sites contributing to
the error decreases by a factor of at least order $\lambda^3$. Thus
\[
 \cB(R)\lesssim\lambda\cB(\lceil R/\lambda\rceil)
 \lesssim\lambda\cB(s)+\frac{R^3}{\lambda^2}g(s+1)^2 .
\]
If $\lceil R/\lambda\rceil\le s$ the first term alone suffices.
As $R^{-3}\asymp tM(t)$, we obtain
\begin{equation}\label{field-fourth}
 M(t)^4\lesssim\lambda tM(t)\cB(s)+\lambda^{-2}g(s+1)^2 .
\end{equation}
This holds also for $tM(t)>1$ since $\cB(s)\ge1$.

Return to $M(t)=v/4$. If $g(s+1)\le a v^2$, fix $\lambda=\lambda(a)$
large enough to absorb the second term into the left-hand side.
Then $t\gtrsim_a v^3/\cB(s)$, as required. Substituting in \eqref{tilt}
gives the stated probability bound, even with $g(s+1)$ in the hypothesis.
Exhaustion with $I=\Lambda_L$ fixed proves \eqref{general-tail}.
\end{proof}

\smallskip\noindent
\emph{Uniform fields.}
For $I=V$ in a free cube with uniform field $h$, we have $M(h)\to m(h)$
as the cube grows.
Indeed, by Griffiths' inequalities the mean at each site with a
$j$-box inside $V$ lies between $\av{\sigma_0}_{\Lambda_j,h}^{\ff}$
and $m(h)$. Average and let $V$ grow, then $j\to\infty$.
Taking the limit in \eqref{field-fourth} and considering which term
is larger gives, for $h>0$, $r\ge1$ and $\lambda\ge1$,
\begin{equation}\label{window}
       m(h)\lesssim(\lambda h\cB(r))^{1/3}+\sqrt{g(r+1)/\lambda}.
\end{equation}

Conversely take $I=\Lambda_r$ in the infinite-volume free state.
A field on $I$ alone produces mean at most $m(h)$ at every site.
Integrating and using symmetry, Jensen's inequality and
\eqref{blockvar}--\eqref{leb} gives, for $h>0$,
\begin{equation}\label{mag-lower}
 m(h)\ge\frac{\log\mu_0(e^{h S_I})}{h|I|}
 \ge\frac{\log\cosh(h\mu_0(|S_I|))}{h|I|}
 \gtrsim\min\{h\chi_r,\sqrt{\chi_r/|I|}\}.
\end{equation}
Here $\log\cosh x\gtrsim\min\{x^2,x\}$ for $x\ge0$.

\subsection{The marks contributing to the susceptibility}

Let $Z_D(u)=2^{-|V|}\sum_\sigma
\exp(\bc\sum_{xy\in E}\sigma_x\sigma_y+uS_I)$.
The identity $|I|uM(u)=u\partial_u\log Z_D(u)$ suggests counting powers
of $u$. In the random-current expansion \cite{Aiz,AD}, put $n_e$ copies
on each edge and $j_x$ marks at each $x\in I$. Expanding the exponentials
and summing over spins gives weight
\[
 \frac{1}{Z_D(u)}
 \prod_{e\in E}\frac{\bc^{n_e}}{n_e!}
 \prod_{x\in I}\frac{u^{j_x}}{j_x!}
\]
when the degree plus the number of marks is even at every vertex,
and zero otherwise. The expected number of marks is $|I|uM(u)$.
In particular, $|I|tM(t)$ in the probability bound \eqref{tilt} is the
expected number of marks at field $t$. The condition \eqref{balance}
allows at most one mark on average per $R^3$ field sites.

For the variance take two independent currents, red and blue.
Components refer to the union of their edges, including isolated
vertices. Write $N_{\rm r},N_{\rm b}$ for the numbers of marks of each
colour and $N_2$ for the number of components with exactly two marks.
Differentiating twice and averaging the $Z_D''/Z_D$ term over the two
colours gives
\begin{equation}\label{mark-count}
 |I|u^2M'(u)=
 \E\left[\binom{N_{\rm r}}2+\binom{N_{\rm b}}2-N_{\rm r}N_{\rm b}\right]
 =\E N_2 .
\end{equation}
For the last identity, condition on the uncoloured configuration
and label all copies and marks. All admissible colourings have equal
weight, since $\binom{n}{j}/n!=1/(j!(n-j)!)$ for each edge or site. A selected pair of marks contributes $+1$ for equal
colours and $-1$ otherwise. If the component of one selected mark
contains an unselected mark, switch the colours of these two marks
and of the edge copies on a path between them, possibly empty. Choose
the marks and path from the labelled uncoloured configuration and the
selected pair. This involution preserves parity and reverses the
contribution. Each component has an even number of marks of each colour,
so the only surviving pairs are alone in a component and of the same
colour. In particular $\E N_2\le\E(N_{\rm r}+N_{\rm b})/2=|I|uM(u)$,
proving the first assertion of \eqref{suppression}.

Two pairs that meet cease to contribute to \eqref{mark-count}. To
compare their weight with that of a single pair, let $H$ be the induced
graph left after removing all components carrying marks. Put $I_H=I\cap H$.
On $H$ let $G_H$ denote the free zero-field pair and put
\[
 q_z=\sum_{a\in I_H}G_H(a,z),\qquad
 \cI_H=\tfrac12\left(3\av{S_{I_H}^2}_{H,0}^{\,2}
                         -\av{S_{I_H}^4}_{H,0}\right).
\]
All sums are zero if $I_H$ is empty. We claim
\begin{equation}\label{insert}
        |I|M'(u)=\E\sum_{z\in I_H}q_z,\qquad
        u^4\E\cI_H\le2|I|uM(u).
\end{equation}

For currents on $H$ with prescribed odd-degree sets, use the product
of the edge weights above divided by $Z_H(0)^2$ for the two currents.
Write $ab$ for the odd-degree set $\{a\}\mathbin{\triangle}\{b\}$.
The mass with sources $ab,cd$ is $G_H(a,b)G_H(c,d)$ by the spin
expansion. Each pair is connected in its current by parity. Denote the
mass for which all four labels lie in one component by $J(a,b,c,d)$.
Switching along a path changes the source status of its endpoints in
both currents \cite[Section~3]{AD}. In particular
\begin{align}
 &G_H(a,b)G_H(c,d)+G_H(a,c)G_H(b,d)+G_H(a,d)G_H(b,c)\notag\\
 &\hspace{4em}=\av{\sigma_a\sigma_b\sigma_c\sigma_d}_{H,0}
                                      +2J(a,b,c,d).\label{four-switch}
\end{align}
Indeed, start with all four sources in the first current. Exactly one
pairing is possible if the labels lie in two components and all three
are possible if they lie in one. Switching gives equal connected masses
in the three pairings. This counts labels with multiplicity, allowing
zero-length paths. Summing over ordered $a,b,c,d\in I_H$ identifies
$\cI_H$ with the total intersection mass.

Distinguish one marked component and fix all other marked components,
including their internal configurations. Let $H$ temporarily denote
the complement of these fixed components. All edges crossing to $H$
are empty. The weight of the fixed configurations times
$Z_H(0)^2/Z_D(u)^2$ is exactly the probability that these are
\emph{all} the marked components. Thus after removing the distinguished
marks we can sum the remaining currents on $H$ with the normalization
above and then average over the original random $H$.

For two marks the remaining sources are $ab,\varnothing$ or the reverse.
Inserting the marks gives $\E N_2=(2u^2/2!)\E\sum_z q_z$. The factor
two chooses the colour and $2!$ accounts for the two orders, or for
the factorial at one site when $a=b$. For two marks of each colour
the remaining sources are $ab,cd$ and all four labels must be connected.
If $N_{2,2}$ counts such components, this gives
\[
 \frac{u^4}{2!\,2!}\E\cI_H=\E N_{2,2}
           \le\tfrac14\E(N_{\rm r}+N_{\rm b})=\tfrac12|I|uM(u).
\]
Together with \eqref{mark-count} this proves \eqref{insert}.

\subsection{Intersections and the bubble sum}

\begin{proof}[Conclusion of the proof of Lemma~\ref{l:response}]
If $uM(u)\le R^{-3}$ and $uM'(u)$ is comparable to $M(u)$, then
$M'(u)\gtrsim R^3 M(u)^2$. Pairs at distance at most $R$ contribute
at most $\chi_R$ per site by \cite[Corollary~1.3]{DSS}.
To control the contribution of longer pairs, we need the following
lemma, which is a direct consequence of a one-bubble inequality
for finite graphs~\cite[Theorem~4.2, (15)]{Hua}. To make the argument
more self-contained, we include a sketch of the proof in
Appendix~\ref{s:bubble-proof}.

\begin{lemma}\label{l:one-bubble}
Let $H$ be a finite ferromagnetic Ising graph at zero field.
Extend $J$ in \eqref{four-switch} by multilinearity from point masses
to functions on $V(H)$. For nonnegative functions $f_1,\ldots,f_4$
on $V(H)$, put
\[
 h_i(z)=\sum_{a\in V(H)} f_i(a)G_H(a,z),\qquad
 h_*(z)=\min_{1\le i\le4} h_i(z).
\]
Then for every $Q\subseteq V(H)$,
\[
 \left(\sum_{z\in Q}h_*(z)^2\right)^2
 \le 8J(f_1,f_2,f_3,f_4)\sum_{z,w\in Q}G_H(z,w)^2 .
\]
\end{lemma}

On each fixed $H$, take $Q=I_H$ and $f_i=\1_{I_H}$ for all $i$.
Then $h_*(z)=q_z$ and $J(f_1,f_2,f_3,f_4)=\cI_H$ by
\eqref{four-switch}. Thus
\begin{equation}\label{meeting}
 \left(\sum_{z\in I_H}q_z^2\right)^2
            \lesssim \cI_H\sum_{z,w\in I_H}G_H(z,w)^2 .
\end{equation}
By \eqref{insert} and Cauchy--Schwarz,
$(uM'(u))^2\le u^2|I|^{-1}\E\sum_z q_z^2$.
Take square roots in \eqref{meeting}, average, and apply Cauchy--Schwarz
again. By \eqref{insert},
\begin{align}
 (uM'(u))^4
 &\lesssim \frac{u^4}{|I|^2}\E\cI_H\,
                      \E\sum_{z,w\in I_H}G_H(z,w)^2\notag\\
 &\lesssim uM(u)\big(\cB(R)+g(R+1)M'(u)\big).\label{diff}
\end{align}
For nearby pairs we used $G_H(z,w)\le G(z-w)$. Beyond distance $R$
we bounded one factor by $g(R+1)$ and summed the other by
\eqref{insert}. When $uM(u)\le R^{-3}$ we can use $uM'(u)\le M(u)$ and
$g(R+1)^2\lesssim\cB(R)/R^3$ from \eqref{mms}. Consequently
\[
 (uM'(u))^4\lesssim \frac{\cB(R)}{R^3}
      +\left(\frac{\cB(R)}{R^3}\right)^{1/2}M(u)^2.
\]
If $M(u)^4\ge\cB(R)/R^3$, the second term suffices. Otherwise
$uM'(u)\le M(u)$ gives \eqref{suppression} directly.
\end{proof}

\appendix
\section{Further estimates for FK connections
  \texorpdfstring{and spin correlations}{and spin correlations}}\label{s:targets}

\subsection{An energy bound and annulus crossings}\label{s:cap}
The set version of Theorem~\ref{t:three} allows us to estimate the
probability that two deterministic sets are joined by an FK cluster.
The relevant energy has kernel $\sqrt{\phi(x\go y)}$.

\begin{proposition}\label{p:targets}
In the setting of Theorem~\ref{t:three}, define, for a nonempty finite set $K$,
\[
 \operatorname{cap}(K)^{-1}
 =\inf_{\mu\in\mathcal P(K)}
   \sum_{x,y\in K}\mu(x)\mu(y)\sqrt{\phi(x\go y)},
\]
where $\mathcal P(K)$ is the set of probability measures on $K$.
For nonempty finite sets $K,L$, put $b=\min_{x\in K,\,u\in L}\phi(x\go u)$.
Then
\begin{equation}\label{targets}
 \phi(K\go L)\ge
 \frac{b\operatorname{cap}(K)\operatorname{cap}(L)}
 {4+b\operatorname{cap}(K)\operatorname{cap}(L)}.
\end{equation}
\end{proposition}

\begin{proof}
By exhaustion we may assume that the graph is finite, since the energies
on $K$ and $L$ converge uniformly in the weights.
Assume $b>0$ and take minimizers $\mu$ on $K$ and $\nu$ on $L$.
For $x\in K$, weight each connection to $L$ by the reciprocal of its probability.
The resulting sum
\[
 Z=\sum_{u\in L}\nu(u)\frac{\1_{\{x\go u\}}}{\phi(x\go u)}
\]
has mean one. By \eqref{three} with target $\{x\}$,
\[
 \E_\phi Z^2\le 2\sum_{u,v\in L}
 \frac{\nu(u)\nu(v)\sqrt{\phi(u\go v)}}{\sqrt{\phi(x\go u)\,\phi(x\go v)}}
 \le\frac{2}{b\operatorname{cap}(L)}.
\]
Consequently $p_x:=\phi(x\go L)\ge b\operatorname{cap}(L)/2$.

Now put $W=\sum_{x\in K}\mu(x)\1_{\{x\go L\}}/p_x$. The probability
that $x,y$ reach $L$ in distinct clusters is at most $p_xp_y$. Indeed,
after exposing the cluster of $x$ the remaining law is free, and removing
vertices can only decrease the probability that $y$ reaches $L$. For a
single cluster use \eqref{three} with target $L$. It follows that
\[
 \E_\phi W^2\le 1+2\sum_{x,y\in K}
 \frac{\mu(x)\mu(y)\sqrt{\phi(x\go y)}}{\sqrt{p_xp_y}}
 \le 1+\frac{4}{b\operatorname{cap}(K)\operatorname{cap}(L)} .
\]
Since $\E_\phi W=1$, Cauchy--Schwarz gives \eqref{targets}.
\end{proof}

\textit{Connected sets in three dimensions.}
For $\phi=\piz$ we have $\phi(x\go y)=G(x-y)$. Under \UB,
every finite connected set $K$ of diameter $r\ge1$ satisfies
\[
 \operatorname{cap}(K)\asymp 1/\sqrt{g(r)}.
\]
Indeed, \eqref{mms} gives $G(x-y)\ge g(3r)\asymp g(r)$ on $K$.
Conversely, from an endpoint of a diameter choose one vertex of $K$
at each integer distance $0,\ldots,r$. The uniform measure on these
vertices has energy at most
$2(r+1)^{-1}\sum_{j=0}^r \sqrt{g(j)}\lesssim \sqrt{g(r)}$, since $\sqrt{g(j)}\lesssim(r/j)^{3/4}\sqrt{g(r)}$
for $1\le j\le r$.

Thus if $K,L$ are connected, of diameters $r,s\le R$ and at distance
comparable to $R$, then
\[
                 \piz(K\go L)\gtrsim\frac{g(R)}{\sqrt{g(r)} \sqrt{g(s)}}.
\]
Here $g(0)=1$, so singletons are allowed. In particular two deterministic
paths of diameter comparable to their separation connect with probability
bounded away from zero. If $K=\{x\}$ and $L$ is any deterministic path
of diameter and distance from $x$ both comparable to $R$, the lower
bound matches the one-arm upper bound, giving $\piz(x\go L)\asymp \sqrt{g(R)}$.

Taking $K=\Lambda_r$ and $L=\partial\Lambda_R$
gives the infinite-volume lower bound in \eqref{finitearm} for $r\le R/2$
since the diameters are $2r$ and $2R+2$ and $\sqrt{g(2R+2)}\asymp \sqrt{g(R)}$.
For $r>R/2$ use monotonicity.

\subsection{Free correlations inside a domain}\label{s:interior}
For a finite induced subgraph $D$ of $\Z^3$, let $S$ be its external vertex
boundary and $G_D$ its free two-point function. For $x,y\in D$,
\begin{equation}\label{error-domain}
 0\le G(x-y)-G_D(x,y)
 \le 2\sqrt{G(x-y)\,\piz(x\go S)\,\piz(y\go S)}.
\end{equation}
To see this, first work in a larger free box and explore all clusters
meeting $S$. Any remaining connection between $x$ and $y$ lies in $D$
and has conditional probability at most $G_D(x,y)$. Bound the probability
of a connection meeting $S$ by \eqref{three} and let the box grow.
For a second bound, write $G_D^+$ and $m_D^+$ for the spin pair and
mean with plus boundary condition. By CBC and GHS,
\begin{equation}\label{interior-ghs}
 0\le G(x-y)-G_D(x,y)\le G_D^+(x,y)-G_D(x,y)
 \le m_D^+(x)m_D^+(y).
\end{equation}
Indeed, fixing the exterior spins to plus induces a nonnegative field
in $D$, which only decreases the spin covariance. If $x,y$ are at
distance at least $R$ from $S$ and $1\le |x-y|=r\le R$, the means are
at most $\piw(R-1)$. By \eqref{mms}, \eqref{powers} and Proposition~\ref{p:sharp},
\[
 0\le1-\frac{G_D(x,y)}{G(x-y)}
       \lesssim\frac{g(R)}{g(r)}\lesssim r/R .
\]
With the stronger input \eqref{relative} the last bound improves to
$C(r/R)^{1+\eps}$.

\subsection{Three points under the bubble bound}\label{s:three-lower}
For three points we can prove the lower bound in Theorem~\ref{t:many}
using \UB{} and Lemma~\ref{l:one-bubble} applied to four point
masses. This avoids both the factorization estimate
\eqref{pair-miss} and the bound \eqref{outside-pin} on the effect
of a distant pin.

Order three distinct points $x,y,z$ so that $r=|x-z|$ is minimal and
$R=|x-y|$ is maximal. Then $|y-z|\ge R/2$. For
$v\in B:=x+\Lambda_{\lfloor r/4\rfloor}$ write
$J$ for minus half the joint fourth cumulant of
$\sigma_x,\sigma_y,\sigma_z,\sigma_v$, as in \eqref{four-switch}.
For the four labels $a_1=x,a_2=y,a_3=z,a_4=v$ set $C_{ij}=\{a_i\go a_j\}$.
By Edwards--Sokal and FKG,
\[
 \piz(\joint(\{x,y,z,v\}))=
 J+\tfrac12\sum_{ij\mid hl}
 \Cov_{\piz}(\1_{C_{ij}},\1_{C_{hl}})\ge J .
\]
Indeed the three pairings count a configuration with two pairs of
labels in distinct clusters once and a configuration with all four
labels together three times. This also covers coinciding labels.

Choose a coordinate attaining $|x-y|=R$ and let $\uu$ be the unit
vector in that direction pointing away from $y$. On
$Q=x+4r\uu+\Lambda_r$ the correlations from $x,z,v$ are comparable
to $g(r)$ and those from $y$ to $g(R)$.
Apply Lemma~\ref{l:one-bubble} in finite free boxes with
$f_2=\delta_y/g(R)$ and $f_i=\delta_{a_i}/g(r)$ for $i=1,3,4$.
Passing to the free limit by convergence of spin moments, we have
$h_*(u)\gtrsim1$ uniformly on $Q$, and the factor $J(f_1,f_2,f_3,f_4)$
becomes $J/(g(r)^3g(R))$. Since $|Q|\asymp r^3$, the lemma and \UB{} give
\[
 r^6g(r)^3g(R)
 \lesssim J\sum_{a,b\in Q}G(a-b)^2
 \lesssim J\,r^6g(r)^2 .
\]
Consequently $\piz(\joint(\{x,y,z,v\}))\gtrsim g(r)g(R)$.
This is \eqref{auxiliary} for $K=\{x,y,z\}$, with auxiliary point $v$
near $x$. The same second moment argument following \eqref{auxiliary}
applies with this $B$, since \eqref{many-upper}--\eqref{many-row}
use only the bubble bound. It gives
$\piz(\joint(K))\gtrsim \sqrt{g(r)} g(R)$, as required.

\subsection{FK capacity and the incipient infinite cluster}\label{s:iic}
For a fixed nonempty finite $K\subset\Z^3$, Cai, Guo, Li and Zeng
\cite[Theorem~A.1 and Lemma~A.2]{CGLZ} prove that
\[
 \operatorname{Cap}_{\rm FK}(K)
 :=\lim_{|z|\to\infty}\frac{\piz(z\go K)}{G(z)}
 \quad\text{exists},\qquad
 \lim_{|z|\to\infty}\frac{G(z-x)}{G(z)}=1\quad(x\in K).
\]
Applying the first step of the proof of Proposition~\ref{p:targets}
to $z$ and $K$ gives
\[
 \operatorname{Cap}_{\rm FK}(K)\ge\tfrac12\operatorname{cap}(K).
\]
Let $\phi_\infty^0$ be the incipient infinite cluster measure constructed
by Panis \cite[Theorem~1.1]{Pan} as the limit of $\piz(\,\cdot\mid 0\go z)$
on cylinder events as $|z|\to\infty$. Cai, Guo, Li and Zeng
\cite[(A.13)]{CGLZ} show that this convergence also holds for
$\joint(K)$ whenever $0\in K$. Thus \eqref{three} and the ratio limit
above give \[
 \phi_\infty^0(0\go x)
 \le\lim_{|z|\to\infty}2\sqrt{G(x)G(z-x)/G(z)}
 =2\sqrt{G(x)}.
\]
Theorem~\ref{t:many} gives a matching lower bound and its extension to
several points.

\begin{corollary}\label{c:iic}
If $0\in K$ and $|K|=k\ge2$, then with the notation of
Theorem~\ref{t:many},
\begin{equation}\label{iic-many}
 \phi_\infty^0(\joint(K))\asymp_k \prod_{j=1}^{k-1}\sqrt{g(L_j)}.
\end{equation}
In particular $\phi_\infty^0(0\go x)\asymp\sqrt{G(x)}$ and for every
fixed integer $m\ge1$,
\[
 \E_{\phi_\infty^0}\big[|\cC(0)\cap\Lambda_R|^m\big]
 \asymp_m (R^3\sqrt{g(R)})^m \qquad(R\ge1).
\]
\end{corollary}

\begin{proof}
For $|z|>2D$, Theorem~\ref{t:many} and \eqref{insert-point} give
\[
 \piz(\joint(K)\mid 0\go z)
 =\frac{\piz(\joint(K\cup\{z\}))}{G(z)}
 \asymp_k \frac{F(K)g(|z|)}{\sqrt{g(D)} G(z)}
 \asymp_k \frac{F(K)}{\sqrt{g(D)}}.
\]
Take $|z|\to\infty$ to obtain \eqref{iic-many}. Expand the moment as a
sum over $m$ sites in $\Lambda_R$. By \eqref{ordered-product} and
\eqref{iic-many}, with $0$ listed first, each summand is comparable
to the product of $\sqrt{g(d_i)}$ for the added sites. Repetitions cost $\sqrt{g(0)}=1$.
Sum in reverse order using \eqref{many-row} for the upper bound.
For the lower bound every distance is at most $2R$ and $\sqrt{g(2R)}\asymp \sqrt{g(R)}$.
\end{proof}

\subsection{A one-bubble bound on finite graphs}\label{s:bubble-proof}

Since the proof of Lemma~\ref{l:one-bubble} is similar to that of
Huang's one-bubble inequality~\cite[Theorem~4.2]{Hua}, we give only
a sketch.

\begin{proof}[Proof sketch]
Write $G$ for $G_H$ and $J$ for $J(f_1,f_2,f_3,f_4)$.
Fix four marks $a_1,\ldots,a_4$ and the labelled total $M$ of four currents.
For $\pi=ij\mid k\ell$, let $R_\pi$ count colourings with sources
$a_i a_j,a_k a_\ell,\varnothing,\varnothing$, and $T$ those in which the first two
colours together connect the marks. Let $[\,\cdot\,]$ denote summation
over totals and marks with weight
$Z_H(0)^{-4}\prod_e (K_e^{M_e}/M_e!)\prod_i f_i(a_i)$, where $K_e$ is the
coupling on edge $e$. By switching as in \eqref{four-switch}, $T$ is
independent of $\pi$ and $[T]=J$.

Group the colours as $(1,3)$ and $(2,4)$. For their marked components
$C_1,C_2$ put $Y=\sum_{z\in Q\cap C_1\cap C_2} b_z$, where
$b_z=h_*(z)^2/\prod_i h_i(z)$, with $0/0=0$. At a common visit to $z$,
switching changes $a_i a_j,\varnothing$ to $a_i z,a_j z$ and similarly for $k,\ell$.
Thus $S=\sum Y$ over the $R_\pi$ colourings is independent of $\pi$, and
$[S]=\sum_{z\in Q}b_z\prod_i h_i(z)=\sum_{z\in Q}h_*(z)^2$.

A common visit may use a sourceless current, so we compare pairings.
Transforming four independent signs per vertex by $O_{ij}=\tfrac12-\delta_{ij}$
gives an expansion in $\mathbb F_2^2$-colours. Incident colours sum to zero
everywhere and agree on a random set of vertices satisfying the FKG
lattice condition by the dimension formula. Let $E_\pi$ be the decreasing event of solvability
with two mark colours paired as in $\pi$. Expanding the four insertions gives
$N\PP(E_\pi)=R_\pi-T/2$, where $N=\sum_\pi R_\pi-T/2$.
Two distinct pairings prescribe four distinct colours and imply the third,
so each pairwise intersection has probability $T/(2N)$. Applying FKG to $E_\pi$ and $E_\rho\cup E_\tau$
for the three pairings $\pi,\rho,\tau$ gives $R_\pi R_\rho\le T(R_\pi+R_\rho)$.

For $D_\pi=\sum Y^2$, Cauchy--Schwarz for each pairing and then over
totals and marks gives
\[
 S^2\le\min\{R_\pi D_\pi,R_\rho D_\rho\}\le T(D_\pi+D_\rho),\qquad
 [S]^2\le J\big([D_\pi]+[D_\rho]\big).
\]
The groups are independent after summing over totals. For sources
$ab,\varnothing$, exposing the marked component and switching $z,w$ bounds
the mass of visits to both sites by
\[
 G(z,w)\big[G(a,z)G(b,w)+G(a,w)G(b,z)\big].
\]
Applying this to both groups and summing over marks gives four terms per
$z,w$, each at most $G(z,w)^2$ since $b_z h_i(z)h_j(z)\le1$ for $i\ne j$.
Hence $[D_\pi]\le4\sum_{z,w\in Q}G(z,w)^2$, as required.
\end{proof}

\phantomsection

\addcontentsline{toc}{section}{\refname}
\begingroup
\small
\begin{thebibliography}{CLMX}

\bibitem[AD]{AD}
M.~Aizenman and H.~Duminil-Copin.
Marginal triviality of the scaling limits of critical 4D Ising and $\phi_4^4$ models.
\journalref{10.4007/annals.2021.194.1.3}{Ann. of Math.}{194}{2021}{163--235}.
Corrigendum,~\journalref{10.4007/annals.2024.199.1.7}{Ann. of Math.}{199}{2024}{479}.
Numbering follows \arx{1912.07973v4}.

\bibitem[Aiz]{Aiz}
M.~Aizenman.
Geometric analysis of $\varphi^4$ fields and Ising models. Parts I and II.
\journalref{10.1007/BF01205659}{Commun. Math. Phys.}{86}{1982}{1--48}.

\bibitem[ADS]{ADS}
M.~Aizenman, H.~Duminil-Copin and V.~Sidoravicius.
Random currents and continuity of Ising model's spontaneous magnetization.
\journalref{10.1007/s00220-014-2093-y}{Commun. Math. Phys.}{334}{2015}{719--742}.

\bibitem[BG]{BG}
M.~J.~Buckingham and J.~D.~Gunton.
Correlations at the critical point of the Ising model.
\journalref{10.1103/PhysRev.178.848}{Phys. Rev.}{178}{1969}{848--853}.

\bibitem[CGLZ]{CGLZ}
Z.~Cai, H.~Guo, X.~Li and Y.~Zeng.
Capacity for critical level-set percolation of the metric-graph Gaussian free field.
\arx{2612.23975v2} (2026).

\bibitem[CGN]{CGN}
F.~Camia, C.~Garban and C.~M.~Newman.
The Ising magnetization exponent on $\Z^2$ is $1/15$.
\journalref{10.1007/s00440-013-0526-8}{Probab. Theory Relat. Fields}{160}{2014}{175--187}.

\bibitem[CLMX]{CLMX}
C.-M.~Chang, R.~Liu, W.-J.~Ma and F.~Xu.
From the 3D lattice Ising model to the Ising CFT. I. A non-Gaussian interacting quantum field theory.
\hexagonref{2612.02172v1} (15 December 2026).

\bibitem[DSS]{DSS}
J.~Ding, J.~Song and R.~Sun.
A new correlation inequality for Ising models with external fields.
\journalref{10.1007/s00440-022-01132-1}{Probab. Theory Relat. Fields}{186}{2023}{477--492}.

\bibitem[DHN]{DHN}
H.~Duminil-Copin, C.~Hongler and P.~Nolin.
Connection probabilities and RSW-type bounds for the two-dimensional FK Ising model.
\journalref{10.1002/cpa.20370}{Commun. Pure Appl. Math.}{64}{2011}{1165--1198}.

\bibitem[DM]{DM}
H.~Duminil-Copin and I.~Manolescu.
Planar random-cluster model: scaling relations.
\journalref{10.1017/fmp.2022.16}{Forum Math. Pi}{10}{2022}{Art.~e23}.

\bibitem[DP]{DP}
H.~Duminil-Copin and R.~Panis.
New lower bounds for the (near) critical Ising and $\varphi^4$ models' two-point functions.
\journalref{10.1007/s00220-025-05236-2}{Commun. Math. Phys.}{406}{2025}{Art.~56}.

\bibitem[DT]{DT}
H.~Duminil-Copin and V.~Tassion.
A new proof of the sharpness of the phase transition for Bernoulli
percolation and the Ising model.
\journalref{10.1007/s00220-015-2480-z}{Commun. Math. Phys.}{343}{2016}{725--745}.
Correction,~\journalref{10.1007/s00220-018-3118-8}{Commun. Math. Phys.}{359}{2018}{821--822}.

\bibitem[ES]{ES}
R.~G.~Edwards and A.~D.~Sokal.
Generalization of the Fortuin--Kasteleyn--Swendsen--Wang representation and Monte Carlo algorithm.
\journalref{10.1103/PhysRevD.38.2009}{Phys. Rev. D}{38}{1988}{2009--2012}.

\bibitem[EGPS]{EGPS}
D.~van Engelenburg, C.~Garban, R.~Panis and F.~Severo.
One-arm exponents of the high-dimensional Ising model.
\arx{2510.23423v2} (2025).

\bibitem[Fis]{Fis}
M.~E.~Fisher.
Rigorous inequalities for critical-point correlation exponents.
\journalref{10.1103/PhysRev.180.594}{Phys. Rev.}{180}{1969}{594--600}.

\bibitem[FKG]{FKG}
C.~M.~Fortuin, P.~W.~Kasteleyn and J.~Ginibre.
Correlation inequalities on some partially ordered sets.
\journalref{10.1007/BF01651330}{Commun. Math. Phys.}{22}{1971}{89--103}.

\bibitem[FSS]{FSS}
J.~Fr\"ohlich, B.~Simon and T.~Spencer.
Infrared bounds, phase transitions and continuous symmetry breaking.
\journalref{10.1007/BF01608557}{Commun. Math. Phys.}{50}{1976}{79--95}.

\bibitem[GLMX]{GLMX}
H.~Ge, X.~Li, W.~Mei and A.~Xia.
The semi-infinite Ising model revisited: sharpness of the surface phase transition
and exponential decay of truncated correlations off criticality.
\arx{2612.03704v1} (2026).

\bibitem[Gla]{Gla}
N.~Gladkov.
Percolation inequalities and decision trees.
\arx{2408.08457v2} (2024).

\bibitem[GHS]{GHS}
R.~B.~Griffiths, C.~A.~Hurst and S.~Sherman.
Concavity of magnetization of an Ising ferromagnet in a positive external field.
\journalref{10.1063/1.1665211}{J. Math. Phys.}{11}{1970}{790--795}.

\bibitem[Hua1]{Hua}
T.~C.~Huang.
A one-bubble inequality and non-Gaussian limits of the critical three-dimensional Ising model.
\hexagonref{2612.01421v1} (12 December 2026).

\bibitem[Hua2]{HuaCFT}
T.~C.~Huang.
Construction of the three-dimensional Ising conformal field theory.\newline
\hexagonref{2612.02399v2} (16 December 2026).

\bibitem[H\"ub]{Hub}
K.~H\"ubner.
Strict relative bubble growth and spin decay in the three-dimensional Ising model.
\hexagonref{2612.02410v2} (2026).

\bibitem[Hut]{Hut}
T.~Hutchcroft.
Critical long-range percolation II: Low effective dimension.
\arx{2508.18808} (2025).

\bibitem[KS]{KS}
D.~G.~Kelly and S.~Sherman.
General Griffiths' inequalities on correlations in Ising ferromagnets.
\journalref{10.1063/1.1664600}{J. Math. Phys.}{9}{1968}{466--484}.

\bibitem[KL]{KL}
S.~Kullback and R.~A.~Leibler.
On information and sufficiency.
\journalref{10.1214/aoms/1177729694}{Ann. Math. Statist.}{22}{1951}{79--86}.

\bibitem[Leb]{Leb}
J.~L.~Lebowitz.
GHS and other inequalities.
\journalref{10.1007/BF01646608}{Commun. Math. Phys.}{35}{1974}{87--92}.

\bibitem[MMS]{MMS}
A.~Messager and S.~Miracle-Sol\'e.
Correlation functions and boundary conditions in the Ising ferromagnet.
\journalref{10.1007/BF01040105}{J. Stat. Phys.}{17}{1977}{245--262}.

\bibitem[Pan]{Pan}
R.~Panis.
The incipient infinite cluster of the FK-Ising model in dimensions $d\ge3$
and the susceptibility of the high-dimensional Ising model.
\journalref{10.1007/s00440-025-01452-y}{Probab. Theory Relat. Fields}{194}{2026}{2055--2097}.
\arx{2406.15243}.

\bibitem[Pei]{Pei}
Y.~R.~Pei.
Polynomial one-arm decay for the critical Ising model in dimension three.
\arx{2612.12311v1} (2026).

\bibitem[Shm]{Shm}
Y.~Shmalo.
Strict power decay of critical Ising correlations in three dimensions.
\href{https://doi.org/10.5281/zenodo.25190341}{Zenodo:25190341, v3} (2026).

\bibitem[Tas]{Tas}
H.~Tasaki.
Hyperscaling inequalities for percolation.
\journalref{10.1007/BF01221396}{Commun. Math. Phys.}{113}{1987}{49--65}.

\bibitem[Wan]{Wan}
G.~Wang.
Strict infrared decay, non-Gaussianity and rotational invariance in the critical three-dimensional Ising model.
\hexagonref{2612.02303v2} (2026).

\bibitem[Wu]{Wu}
T.~T.~Wu.
Theory of Toeplitz determinants and the spin correlations of the two-dimensional Ising model. I.
\journalref{10.1103/PhysRev.149.380}{Phys. Rev.}{149}{1966}{380--401}.

\end{thebibliography}
\endgroup
\end{document}